\pdfoutput=1
\documentclass[preprint,3p,times,nopreprintline]{elsarticle}
\biboptions{sort}

\usepackage[T1]{fontenc}

\usepackage{tikz-cd}
\usepackage[utf8]{inputenc}
\usepackage{amsmath,amssymb,amsthm,mathtools}
\usepackage{array}
\usepackage{enumitem,microtype}
\setlist[enumerate]{label=\textup{(\roman*)},leftmargin=*,itemsep=3pt}
\setlist[itemize]{leftmargin=*,itemsep=3pt}
\allowdisplaybreaks[1]
\usepackage[hidelinks]{hyperref}
\hypersetup{
  hypertexnames=false,
  pdftitle={Representations of complete quantale-enriched categories via multi-adjoint frames},
  pdfkeywords={quantale-enriched category, multi-adjoint frame, Isbell adjunction, Kan adjunction, representation theorem, quantaloid}
}
\DeclareMathAlphabet{\mathcal}{OMS}{cmsy}{m}{n}
\renewcommand{\phi}{\varphi}

\newtheorem{theorem}{Theorem}[section]
\newtheorem{proposition}[theorem]{Proposition}
\newtheorem{lemma}[theorem]{Lemma}
\newtheorem{corollary}[theorem]{Corollary}

\theoremstyle{definition}
\newtheorem{definition}[theorem]{Definition}
\newtheorem{example}[theorem]{Example}

\theoremstyle{remark}
\newtheorem{remark}[theorem]{Remark}
\newtheorem*{remark*}{Remark}

\newcommand{\id}{\mathrm{id}}
\newcommand{\FixOp}{\operatorname{Fix}}

\newcommand{\im}{\operatorname{Im}}
\newcommand{\op}{\mathrm{op}}

\newcommand{\conj}{\mathbin{\&}}
\newcommand{\implone}{\mathbin{\swarrow}}
\newcommand{\impltwo}{\mathbin{\nwarrow}}
\newcommand{\qleft}{\mathbin{/}}
\newcommand{\qright}{\mathbin{\backslash}}
\newcommand{\qrel}{\mathrel{\ooalign{\hfil$\circ$\hfil\cr$\longrightarrow$\cr}}}

\newcommand{\ct}[3][]{#2\mathbin{\rightarrowtail\if\relax\detokenize{#1}\relax\else_{#1}\fi}#3}
\newcommand{\two}{\mathbf2}

\newcommand{\da}{\downarrow}
\newcommand{\ua}{\uparrow}
\newcommand{\ra}{\rightarrow}

\newcommand{\bv}{\bigvee}
\newcommand{\bw}{\bigwedge}

\newcommand{\tr}{\triangleright}

\newcommand{\dv}{\dashv}

\newcommand{\lam}{\lambda}

\newcommand{\CK}{\mathcal{K}}
\newcommand{\CL}{\mathcal{L}}
\newcommand{\CM}{\mathcal{M}}

\newcommand{\CP}{\mathcal{P}}
\newcommand{\CQ}{\mathcal{Q}}
\newcommand{\CR}{\mathcal{R}}

\newcommand{\sV}{\mathsf{V}}

\newcommand{\sY}{\mathsf{Y}}

\newcommand{\bbA}{\mathbb{A}}
\newcommand{\bbB}{\mathbb{B}}
\newcommand{\bbC}{\mathbb{C}}

\newcommand{\bbL}{\mathbb{L}}

\newcommand{\bbP}{\mathbb{P}}

\newcommand{\bbX}{\mathbb{X}}
\newcommand{\bbY}{\mathbb{Y}}
\newcommand{\bbZ}{\mathbb{Z}}

\newcommand{\arr}{\mathbf{arr}}
\newcommand{\ob}{\mathbf{ob}}
\newcommand{\Cat}{\mathbf{Cat}}

\newcommand{\Dist}{\mathbf{Dist}}

\newcommand{\Rel}{\mathbf{Rel}}

\newcommand{\QCat}{\CQ\text{-}\Cat}

\newcommand{\CQDist}{\CQ\text{-}\Dist}

\newcommand{\CQRel}{\CQ\text{-}\Rel}

\newcommand{\CPd}{\CP^{\dag}}

\newcommand{\sYd}{\sY^{\dag}}

\let\ordinaryto\to
\input diagxy
\let\to\ordinaryto
\renewcommand{\two}{\mathbf2}

\def\rto{{\bfig\morphism<180,0>[\mkern-4mu`\mkern-4mu;]\place(82,0)[\mapstochar]\efig}}

\numberwithin{equation}{section}
\begin{document}
\begin{frontmatter}

\title{Representations of complete quantale-enriched categories via multi-adjoint frames}
\author[aff1,aff2]{Xiaoye Tang\corref{cor1}}
\ead{tang.xiaoye@qq.com}
\cortext[cor1]{Corresponding author.}
\affiliation[aff1]{
    organization={Yunnan Key Laboratory of Complex Systems and Brain-Inspired Intelligence, Kunming University of Science and Technology},
    city={Kunming},
    state={Yunnan},
    postcode={650500},
    country={China}
}
\affiliation[aff2]{
    organization={Faculty of Science, Kunming University of Science and Technology},
    city={Kunming},
    state={Yunnan},
    postcode={650500},
    country={China}
}

\begin{abstract}
Representation theorems are established for individual fibres of the fixed-point categories of Isbell, Kan and dual Kan adjunctions between quantaloid-enriched categories and applied to the three kinds of multi-adjoint concept lattices. Extending the notion of a multi-adjoint frame to the setting of categories enriched in a commutative unital quantale, we characterize those separated complete quantale-enriched categories which are representable by contexts of a fixed multi-adjoint frame. In particular, over the two-element quantale, a multi-adjoint frame represents every complete lattice if and only if it represents the two-element chain.
\end{abstract}


\end{frontmatter}

\section{Introduction}
\label{sec:introduction}

The theory of quantaloid-enriched categories, initiated by Walters~\cite{Walters1981} and further developed by Rosenthal~\cite{Rosenthal1996} and Stubbe~\cite{Stubbe2005,Stubbe2006}, has found important applications in fuzzy set theory, particularly in the study of many-valued sets and many-valued preorders~\cite{Stubbe2014,GutierrezGarciaLaiShen2018}. It also provides a unified framework for the construction and representation of concept lattices in formal concept analysis (FCA) and rough set theory (RST)~\cite{ShenZhang2013,Shen2014,LaiShen2017,LaiShen2021}.

Explicitly, given a small quantaloid $\CQ$, a $\CQ$-distributor $\phi\colon \bbX\qrel \bbY$ between $\CQ$-categories $\bbX$ and $\bbY$ induces three pairs of adjoint $\CQ$-functors between the (co)presheaf $\CQ$-categories of $\bbX$ and $\bbY$, namely, the Isbell adjunction $\phi_\uparrow\dv\phi^\downarrow$, the Kan adjunction $\phi^*\dv\phi_*$ and the dual Kan adjunction $\phi_\dagger\dv\phi^\dagger$~\cite{ShenZhang2013,Shen2014}. The fixed points of these adjunctions form separated complete $\CQ$-categories
\[
\CM_\phi:=\FixOp(\phi^\da\phi_\ua),\quad
\CK_\phi:=\FixOp(\phi_*\phi^*),\quad
\CK^\dagger_\phi:=\FixOp(\phi^\dagger\phi_\dagger).
\]
In the terminology of FCA and RST, a $\CQ$-distributor $\phi\colon\bbX\qrel\bbY$ gives rise to a multi-typed and multi-valued context $(X,Y,\phi)$, where $X=\bbX_\ob$ and $Y=\bbY_\ob$ are the sets of attributes and objects, respectively. The above fixed-point $\CQ$-categories $\CM_\phi$, $\CK_\phi$ and $\CK^\dagger_\phi$ may be viewed as the categorical counterparts of the formal concept lattice, the property-oriented concept lattice and the object-oriented concept lattice of $(X,Y,\phi)$, respectively~\cite{LaiShen2021}. Lai and Shen~\cite{LaiShen2017} established general representation theorems for fixed points of adjoint $\CQ$-functors, which apply in particular to these three kinds of ``concept lattices''.

The theory of multi-adjoint concept lattices, developed by Medina, Ojeda-Aciego and Ruiz-Calvi\~no~\cite{Medina2009}, unifies several fuzzy extensions of FCA. Subsequently, Medina~\cite{Medina2012} introduced multi-adjoint property-oriented and object-oriented concept lattices in the setting of RST. Representation theorems for these three kinds of concept lattices were also established in the above-mentioned works. As a basic notion of this theory, an adjoint triple $(\conj,\implone,\impltwo)$ with respect to posets $L_1,L_2,P$ is characterized by
\[
 x\conj y\le z
 \iff x\le z\implone y
 \iff y\le z\impltwo x
\]
for all $x\in L_1$, $y\in L_2$ and $z\in P$.

Given complete lattices $L_1,L_2,P$, the three kinds of multi-adjoint frames are given by families of adjoint triples with respect to $(L_1,L_2,P)$, $(P,L_2,L_1)$ and $(L_1,P,L_2)$, respectively. Motivated by the fact that composition and the two implications in a quantaloid form an adjoint triple, Lai and Shen~\cite{LaiShen2021} constructed a quantaloid for each kind of frame. Expressing the respective contexts as quantaloid-valued relations $\phi^{\mathrm F}$, $\phi^{\mathrm P}$ and $\phi^{\mathrm O}$, they showed that the corresponding multi-adjoint concept lattices are isomorphic to the fibres
\[
 (\CM_{\phi^{\mathrm F}})_0,\quad
 (\CK_{\phi^{\mathrm P}})_\infty,\quad
(\CK^\dagger_{\phi^{\mathrm O}})_{-1},
\]
respectively~\cite[Theorems~4.2, 5.4 and~5.7]{LaiShen2021}.

In view of these results, Lai and Shen~\cite[Section~6]{LaiShen2021} asked whether their general results on fixed points of adjoint $\CQ$-functors~\cite{LaiShen2017} could be applied to derive further representation theorems for these three kinds of multi-adjoint concept lattices. The difficulty in applying these results directly lies in the fact that the representation theorems in~\cite{LaiShen2017} characterize the entire fixed-point $\CQ$-categories, whereas the above multi-adjoint concept lattices are given by individual fibres of these categories. In this paper, we give an affirmative answer to this question by establishing representation theorems for individual fibres of the fixed-point categories of Isbell, Kan and dual Kan adjunctions.

Observe that the $q$-fibre of a $\CQ$-category is naturally enriched in the endomorphism quantale $\CQ(q,q)$. In the three quantaloids constructed by Lai and Shen~\cite{LaiShen2021}, the endomorphism quantales at $0$, $\infty$ and $-1$, respectively, are all isomorphic to the two-element quantale $\two$. Since separated complete $\two$-categories are precisely complete lattices, it is natural to replace $\two$ at the indicated objects by a commutative unital quantale $\sV$. This observation leads us to extend the notion of a multi-adjoint frame to the setting of $\sV$-categories and establish representation theorems for separated complete $\sV$-categories. The resulting multi-adjoint frames are called \emph{balanced multi-adjoint frames over $\sV$}.

As observed in~\cite[Section~7.2]{ShenTang2022}, a two-variable adjunction between posets regarded as $\two$-categories is precisely an adjoint triple. In~\cite{ShenTang2022}, two-variable $\sV$-adjunctions were used to construct Isbell and Kan adjunctions between $\sV$-functor categories and to establish representation theorems for their fixed points. In our extension of multi-adjoint frames, $L_1$ and $L_2$ carry separated complete $\sV$-category structures $\bbL_1$ and $\bbL_2$, respectively, with $P$ remaining an ordinary complete lattice. We show that for a given balanced formal frame, the restrictions of the Isbell adjunctions to the $0$-fibres all arise from a single two-variable $\sV$-adjunction (Remark~\ref{rem:two-variable-isbell}).

With the necessary background on quantaloids and quantaloid-enriched categories introduced in Section~\ref{sec:quantaloid-preliminaries}, we establish representation theorems for individual fibres of the fixed-point categories of Isbell, Kan and dual Kan adjunctions in Section~\ref{sec:fibre-representations} (Theorems~\ref{thm:fibre-isbell}, \ref{thm:fibre-kan} and~\ref{thm:fibre-dual-kan}). In Section~\ref{sec:multi-adjoint-representations}, we construct the quantaloids
\[
 \CQ^{\mathrm F}_{\CL,\sV},\quad
 \CQ^{\mathrm P}_{\CL,\sV},\quad
 \CQ^{\mathrm O}_{\CL,\sV}
\]
associated with the three kinds of balanced multi-adjoint frames over $\sV$, respectively (Propositions~\ref{prop:special-quantaloid}, \ref{prop:property-quantaloid} and~\ref{prop:object-quantaloid}). Based on these constructions, we obtain the following main results in Sections~\ref{sec:multi-adjoint-representations} and~\ref{sec:fixed-frame}.
\begin{enumerate}[label=(\arabic*)]
\item Given a context $(X,Y,\phi)$ of a balanced multi-adjoint frame over $\sV$, we establish representation theorems for the separated complete $\sV$-categories
\[
 (\CM_{\phi})_0,\quad
 (\CK_{\phi})_\infty,\quad
 (\CK^\dagger_{\phi})_{-1}
\]
in the formal, property-oriented and object-oriented cases, respectively (Theorems~\ref{rep:thm:representation}, \ref{par:thm:P} and~\ref{par:thm:O}).
\item Given a balanced multi-adjoint frame $\CL$ over $\sV$, we characterize the separated complete $\sV$-categories representable by contexts of $\CL$ in terms of pairs of $\sV$-adjunctions (Theorems~\ref{ff:thm:criterion}, \ref{ff:thm:criterion-P} and~\ref{ff:thm:criterion-O}). We show that representability can depend on the enrichment even when the underlying complete lattice is fixed (Example~\ref{ff:ex:enrichment}). For a fixed type map, we determine the least relation inducing a given restricted Isbell adjunction and the greatest one in the Kan and dual Kan cases. We also characterize when the restricted adjunction uniquely determines the relation (Propositions~\ref{ff:prop:extremal-context}, \ref{ff:prop:extremal-context-P} and~\ref{ff:prop:extremal-context-O}).
\item A multi-adjoint frame over $\two$ represents every complete lattice if and only if it represents the two-element chain (Theorem~\ref{ff:thm:boolean-formal} and Corollaries~\ref{ff:cor:boolean-P} and~\ref{ff:cor:boolean-O}).
\end{enumerate}

\section{Quantaloids and quantaloid-enriched categories}
\label{sec:quantaloid-preliminaries}

We recall the notions and notation used below, following~\cite[Section~2]{LaiShen2021} and~\cite[Chapter~3]{Shen2014}.

\subsection{Quantaloids}

A \emph{quantaloid} $\CQ$ is a category whose hom-sets are complete lattices and whose composition preserves arbitrary joins in each variable. Thus, for any arrows $u\colon p\to q$ and $v\colon q\to r$, there are adjunctions
\[
 {-}\circ u\dv {-}\qleft u\colon\CQ(p,r)\to\CQ(q,r)
 \quad\text{and}\quad
 v\circ{-}\dv v\qright{-}\colon\CQ(p,r)\to\CQ(p,q).
\]
The \emph{left} and \emph{right implications} $\qleft$ and $\qright$ are characterized by
\begin{equation}
\label{eq:residuation}
 v\circ u\le w\iff v\le w\qleft u\iff u\le v\qright w
\end{equation}
for all $w\in\CQ(p,r)$. Associativity yields the interchange identity $(v\qright w)\qleft u=v\qright(w\qleft u)$ whenever both sides are defined. Throughout, $\CQ$ is small, with object set $\CQ_\ob$ and arrow set $\CQ_\arr$. We write $\bot_{p,q}$ and $\top_{p,q}$ for the bounds of $\CQ(p,q)$ and $\id_q$ for the identity on $q$. A one-object quantaloid is precisely a unital quantale. In particular, $\CQ_q:=\CQ(q,q)$ is a unital quantale for each $q\in\CQ_\ob$.

\subsection{\texorpdfstring{$\CQ$}{Q}-relations}

A \emph{$\CQ$-typed set} is a set $X$ with a type map $|-|\colon X\to\CQ_\ob$. Its \emph{fibre} over $q$ is $X_q=\{x\in X\mid |x|=q\}$. A \emph{$\CQ$-relation} $\phi\colon X\rto Y$ between two such sets is a map
\[
 \phi\colon X\times Y\to\CQ_\arr,\quad\text{with}\quad \phi(x,y)\in\CQ(|x|,|y|)
\]
for all $x\in X$ and $y\in Y$. With the pointwise order, $\CQ$-typed sets and $\CQ$-relations form a quantaloid $\CQRel$. For $\phi\colon X\rto Y$, $\psi\colon Y\rto Z$ and $\xi\colon X\rto Z$, composition and implications are given by
\[
\begin{aligned}
 \psi\circ\phi&\colon X\rto Z,
 &(\psi\circ\phi)(x,z)&=\bv_{y\in Y}\psi(y,z)\circ\phi(x,y),\\
 \xi\qleft\phi&\colon Y\rto Z,
 &(\xi\qleft\phi)(y,z)&=\bw_{x\in X}\xi(x,z)\qleft\phi(x,y),\\
 \psi\qright\xi&\colon X\rto Y,
 &(\psi\qright\xi)(x,y)&=\bw_{z\in Z}\psi(y,z)\qright\xi(x,z).
\end{aligned}
\]
The identity on $X$ is given by $\kappa_X(x,x)=\id_{|x|}$ and $\kappa_X(x,y)=\bot_{|x|,|y|}$ for $x\ne y$.

\subsection{\texorpdfstring{$\CQ$}{Q}-categories}

A \emph{$\CQ$-category} $\bbX$ consists of a $\CQ$-typed set $\bbX_\ob$ of objects and a $\CQ$-relation $\bbX\colon\bbX_\ob\rto\bbX_\ob$ satisfying $\kappa_{\bbX_\ob}\le\bbX$ and $\bbX\circ\bbX\le\bbX$. We write $x\in\bbX$ for $x\in\bbX_\ob$ when convenient. For a $\CQ$-typed set $X$, we write $X$ for the \emph{discrete} $\CQ$-category with hom-relation $\kappa_X$ and $*_q$ for the discrete singleton of type $q$. The underlying preorder of $\bbX$ is given by
\[
 x\le y\iff |x|=|y|\ \text{and}\ \id_{|x|}\le\bbX(x,y).
\]
We write $x\cong y$ if $x\le y$ and $y\le x$, and call $\bbX$ \emph{separated} if its underlying preorder is antisymmetric.

A \emph{$\CQ$-functor} $F\colon\bbX\to\bbY$ is a type-preserving map $F\colon\bbX_\ob\to\bbY_\ob$ with $\bbX(x,x')\le\bbY(Fx,Fx')$ for all $x,x'\in\bbX_\ob$. It is \emph{fully faithful} if equality holds for all $x,x'\in\bbX_\ob$, and \emph{essentially surjective} if for each $y\in\bbY_\ob$ there exists some $x\in\bbX_\ob$ such that $Fx\cong y$~\cite[Proposition~3.3.5\textup{(2)}]{Shen2014}. When $\bbY$ is separated, essential surjectivity coincides with surjectivity. A $\CQ$-functor is an isomorphism if and only if it is bijective and fully faithful~\cite[Proposition~2.5]{LaiShen2017}. With the pointwise preorder on functors, $\CQ$-categories and $\CQ$-functors form a locally preordered $2$-category $\QCat$.

An \emph{adjunction} $F\dv G\colon\bbY\to\bbX$ in $\QCat$ consists of $\CQ$-functors $F\colon\bbX\to\bbY$ and $G\colon\bbY\to\bbX$ with $\id_{\bbX}\le GF$ and $FG\le\id_{\bbY}$, or equivalently,
\[
 \bbY(Fx,y)=\bbX(x,Gy)
\]
for all $x\in\bbX_\ob$ and $y\in\bbY_\ob$. For type-preserving maps $F,G$, this equality already implies functoriality~\cite[Proposition~3.2.11]{Shen2014}. For each $q\in\CQ_\ob$, the \emph{fibre} $\bbX_q$ is the $\CQ_q$-category with object set $(\bbX_q)_\ob=\{x\in\bbX_\ob\mid |x|=q\}$ and homs inherited from $\bbX$. Restriction to fibres defines a $2$-functor
\[
 (-)_q\colon\QCat\to\CQ_q\text{-}\Cat,\quad \bbX\mapsto\bbX_q,\quad F\mapsto F_q.
\]
In particular, $F\dv G$ restricts to $F_q\dv G_q\colon\bbY_q\to\bbX_q$, inducing a Galois connection between the underlying preorders~\cite[Section~2.4]{LaiShen2021}.

For a $\CQ$-functor $H\colon\bbX\to\bbX$, let $\FixOp(H)$ be the full subcategory of $\bbX$ on the objects $x$ with $Hx\cong x$~\cite[Section~3]{LaiShen2017}. For an adjunction $F\dv G\colon\bbY\to\bbX$ between separated $\CQ$-categories, $FGF=F$ and $GFG=G$, so $F$ and $G$ restrict to mutually inverse isomorphisms
\begin{equation}
\label{eq:adjoint-fixed-iso}
 \FixOp(GF)\cong\FixOp(FG).
\end{equation}
Moreover, $F$ is surjective if and only if $G$ is fully faithful, or equivalently, $FG=\id_{\bbY}$. Dually, $G$ is surjective if and only if $F$ is fully faithful, or equivalently, $GF=\id_{\bbX}$.

A \emph{$\CQ$-distributor} $\phi\colon\bbX\qrel\bbY$ is a $\CQ$-relation $\phi\colon\bbX_\ob\rto\bbY_\ob$ with $\bbY\circ\phi\circ\bbX=\phi$. The quantaloid $\CQDist$ of $\CQ$-categories and $\CQ$-distributors inherits its local order, composition and implications from $\CQRel$, with $\bbX$ itself as the identity distributor on $\bbX$. Restricting to discrete $\CQ$-categories gives the full subquantaloid $\CQRel$. In particular, any arrow $u\colon p\to q$ represents a distributor $u\colon *_p\qrel *_q$. A \emph{presheaf} and a \emph{copresheaf} of type $q$ on $\bbX$ are distributors $\mu\colon\bbX\qrel *_q$ and $\lam\colon *_q\qrel\bbX$, respectively. They form the $\CQ$-categories $\CP\bbX$ and $\CPd\bbX$ with homs
\[
 \CP\bbX(\mu,\mu')=\mu'\qleft\mu
 \quad\text{and}\quad
 \CPd\bbX(\lam,\lam')=\lam'\qright\lam.
\]
Thus $(\CP\bbX)_q=\CQDist(\bbX,*_q)$ and $(\CPd\bbX)_q=\CQDist(*_q,\bbX)^\op$ as posets. Unless otherwise specified, inequalities, joins and meets of distributors refer to the local order in $\CQDist$.

\begin{lemma}[Yoneda {\cite[Lemma~3.3.9]{Shen2014}}]
\label{lem:yoneda}
The Yoneda and co-Yoneda embeddings $\sY_{\bbX}\colon\bbX\to\CP\bbX$ and $\sYd_{\bbX}\colon\bbX\to\CPd\bbX$, given by $x\mapsto\bbX(-,x)$ and $x\mapsto\bbX(x,-)$, respectively, are fully faithful and satisfy
\[
 \CP\bbX(\sY_{\bbX}x,\mu)=\mu(x)\quad\text{and}\quad\CPd\bbX(\lam,\sYd_{\bbX}x)=\lam(x)
\]
for all $x\in\bbX_\ob$, $\mu\in\CP\bbX$ and $\lam\in\CPd\bbX$.
\end{lemma}

\subsection{Complete \texorpdfstring{$\CQ$}{Q}-categories}
\label{subsec:complete-q-categories}

A $\CQ$-category $\bbX$ is \emph{complete} if $\sY_{\bbX}$ has a left adjoint $\sup_{\bbX}$, or equivalently, if $\sYd_{\bbX}$ has a right adjoint $\inf_{\bbX}$~\cite[Theorem~3.5.11]{Shen2014}. Both $\CP\bbX$ and $\CPd\bbX$ are separated and complete for any $\bbX$~\cite[Proposition~3.3.7 and Example~3.5.12]{Shen2014}. For $u\colon p\to q$, $x\in\bbX_p$ and $y\in\bbX_q$, the \emph{tensor} $u\otimes x\in\bbX_q$ and the \emph{cotensor} $\ct{u}{y}\in\bbX_p$, when they exist, are characterized by
\[
 \bbX(u\otimes x,-)=\bbX(x,-)\qleft u\quad\text{and}\quad \bbX(-,\ct{u}{y})=u\qright\bbX(-,y).
\]
In particular, $u\otimes x\le y\iff u\le\bbX(x,y)\iff x\le\ct{u}{y}$. When needed, we write $u\otimes_{\bbX}x$ and $\ct[\bbX]{u}{y}$ for the tensor and cotensor in $\bbX$, respectively. Joins and meets of objects of the same type are taken in the underlying order of the corresponding fibre.

\begin{proposition}[{\cite[Proposition~3.5.4 and Theorem~3.5.11]{Shen2014}}]
\label{prop:completeness}
A separated $\CQ$-category $\bbX$ is complete if and only if it admits all tensors and cotensors and the underlying order of each fibre $\bbX_q$ is a complete lattice. In this case,
\begin{equation}
\label{eq:fibre-joins-meets}
 \bbX\Big(\bv_{i\in I}x_i,y\Big)=\bw_{i\in I}\bbX(x_i,y)
 \quad\text{and}\quad
 \bbX\Big(y,\bw_{i\in I}x_i\Big)=\bw_{i\in I}\bbX(y,x_i)
\end{equation}
for any family $(x_i)_{i\in I}$ in $\bbX_q$ and any $y\in\bbX_\ob$.
\end{proposition}

\begin{corollary}
\label{lem:complete-fibre}
For any separated complete $\CQ$-category $\bbX$ and $q\in\CQ_\ob$, the fibre $\bbX_q$ is a separated complete $\CQ_q$-category.
\end{corollary}
\begin{proof}
The fibre $\bbX_q$ is separated and its underlying order is a complete lattice by Proposition~\ref{prop:completeness}. For $s\in\CQ(q,q)$ and $x\in\bbX_q$, both $s\otimes x$ and $\ct{s}{x}$ have type $q$. Thus $\bbX_q$ inherits all tensors and cotensors over $\CQ_q$, so the same proposition gives its completeness.
\end{proof}

Let $\bbX$ and $\bbY$ be separated complete $\CQ$-categories. A type-preserving map $F\colon\bbX\to\bbY$ is a left (resp.\ right) adjoint $\CQ$-functor if and only if it preserves tensors (resp.\ cotensors) and arbitrary joins (resp.\ meets) in each fibre~\cite[Proposition~3.5.14]{Shen2014}. For an adjunction $F\dv G\colon\bbY\to\bbX$, the category $\FixOp(GF)$ is separated and complete, with $GF\colon\bbX\to\FixOp(GF)$ left adjoint to the inclusion~\cite[Propositions~3.1 and~4.5]{LaiShen2017}. Since $GFG=G$, the codomain restriction $G\colon\bbY\to\FixOp(GF)$ is right adjoint to the restriction of $F$ to $\FixOp(GF)$. Both $GF$ and $G$ are surjective onto $\FixOp(GF)$, since every fixed point $x$ satisfies $x=G(Fx)$.

Let $F\colon\bbX\to\bbY$ be a $\CQ$-functor with $\bbY$ separated and complete. The direct image $\CQ$-functors $F^\ra\colon\CP\bbX\to\CP\bbY$ and $F^{\nrightarrow}\colon\CPd\bbX\to\CPd\bbY$ are given by
\[
 F^\ra(\mu)=\mu\circ\bbY(-,F-)\quad\text{and}\quad F^{\nrightarrow}(\lam)=\bbY(F-,-)\circ\lam
\]
for all $\mu\in\CP\bbX$ and $\lam\in\CPd\bbX$~\cite[Definition~3.3.12]{Shen2014}. Following~\cite[Definition~5.4.2]{Shen2014}, we call $F$ \emph{sup-dense} if for each $y\in\bbY_\ob$ there exists $\mu\in\CP\bbX$ such that $y=\sup_{\bbY}F^\ra(\mu)$. Equivalently, for all $y,y'\in\bbY_\ob$,
\begin{equation}
\label{eq:sup-density}
 \bbY(y,y')=\bw_{x\in\bbX_\ob}\bbY(Fx,y')\qleft\bbY(Fx,y)
 \quad\text{and}\quad
 y=\bv_{x\in\bbX_\ob}\bbY(Fx,y)\otimes Fx.
\end{equation}
Dually, we call $F$ \emph{inf-dense} if for each $y\in\bbY_\ob$ there exists $\lam\in\CPd\bbX$ such that $y=\inf_{\bbY}F^{\nrightarrow}(\lam)$. Equivalently, for all $y,y'\in\bbY_\ob$,
\begin{equation}
\label{eq:inf-density}
 \bbY(y,y')=\bw_{x\in\bbX_\ob}\bbY(y',Fx)\qright\bbY(y,Fx)
 \quad\text{and}\quad
 y=\bw_{x\in\bbX_\ob}\bigl(\ct{\bbY(y,Fx)}{Fx}\bigr).
\end{equation}
In each of~\eqref{eq:sup-density} and~\eqref{eq:inf-density}, either identity alone characterizes the corresponding density property. The hom characterizations are given in~\cite[Proposition~4.12]{LaiShen2017}. The equivalence of the two identities in each case follows from~\eqref{eq:fibre-joins-meets}, the tensor and cotensor identities and separatedness. For a map $F\colon X\to\bbY_\ob$, we regard $X$ as a discrete $\CQ$-category with $|x|=|Fx|$ for all $x\in X$. Then $F\colon X\to\bbY$ is a $\CQ$-functor, so we may speak of sup-dense and inf-dense maps (see, e.g.,~\cite[Theorem~III.6]{ShenZhang2013FCA}). By~\eqref{eq:sup-density} and~\eqref{eq:inf-density}, both properties depend only on the image of $F$ in $\bbY$.

For a map $f\colon X\to A$ into a complete lattice, \emph{$\vee$-density} and \emph{$\wedge$-density} mean, respectively, that
\[
 a=\bv\{f(x)\mid x\in X,\ f(x)\le a\}\quad\text{and}\quad a=\bw\{f(x)\mid x\in X,\ a\le f(x)\}
\]
for all $a\in A$. For functors into a separated complete category enriched in a unital quantale, we use these terms with respect to the underlying complete lattice. Every $\vee$-dense functor is sup-dense, and every $\wedge$-dense functor is inf-dense~\cite[Proposition~7.1]{LaiShen2017}. The converses fail in general~\cite[Remark~7.2]{LaiShen2017}. By~\eqref{eq:sup-density}, a sup-dense functor is $\vee$-dense if its image is closed under tensors. By~\eqref{eq:inf-density}, an inf-dense functor is $\wedge$-dense if its image is closed under cotensors.

\subsection{Categories enriched in a commutative quantale}
\label{subsec:v-categories}

Let $\sV=(V,*,e)$ be a commutative unital quantale and write $s\ra t=t\qleft s=s\qright t$ for all $s,t\in V$. In a $\sV$-category $\bbX$, the tensor and cotensor identities of Section~\ref{subsec:complete-q-categories} reduce to
\[
 \bbX(s\otimes x,y)=s\ra\bbX(x,y)=\bbX(x,\ct{s}{y})
\]
whenever the indicated objects exist. The quantale $\sV$ itself is a separated complete $\sV$-category with $\sV(s,t)=s\ra t$ for all $s,t\in V$. By the adjoint criterion in Section~\ref{subsec:complete-q-categories}, an adjunction $F\dv G\colon Y\to X$ between the underlying complete lattices of separated complete $\sV$-categories $\bbX$ and $\bbY$ is a $\sV$-adjunction if and only if $F$ preserves tensors or, equivalently, $G$ preserves cotensors.

A \emph{$V$-action}~\cite[Definition~4.1]{Russo2010} on a complete lattice $X$ is a map $\cdot\colon V\times X\to X$ preserving arbitrary joins in each variable and satisfying $e\cdot x=x$ and $(s*t)\cdot x=s\cdot(t\cdot x)$ for all $s,t\in V$ and $x\in X$.

\begin{proposition}[{\cite[Section~2]{Stubbe2007}}]
\label{prop:modules}
On a complete lattice $X$, separated complete $\sV$-category structures $\bbX$ inducing the given order correspond bijectively to $V$-actions via $s\cdot x=s\otimes_{\bbX}x$ and
\begin{equation}
\label{eq:module-hom}
 s\cdot x\le y\iff s\le\bbX(x,y)
 \quad\text{and}\quad
 \bbX(x,y)=\bv\{t\in V\mid t\cdot x\le y\}
\end{equation}
for all $s\in V$ and $x,y\in X$.
\end{proposition}
\begin{proof}
Tensors satisfy the action laws by separatedness and preserve arbitrary joins in each variable since $(-\otimes x)\dv\bbX(x,-)$ and $(s\otimes-)\dv(\ct{s}{-})$. Conversely, given a $V$-action, define $\bbX(x,y)$ by~\eqref{eq:module-hom}. Then $e\le\bbX(x,y)$ if and only if $x\le y$, and $(\bbX(y,z)*\bbX(x,y))\cdot x\le\bbX(y,z)\cdot y\le z$. Thus $\bbX$ is a separated $\sV$-category. The action and the right adjoints of $s\cdot-$ give its tensors and cotensors, so Proposition~\ref{prop:completeness} yields completeness.
\end{proof}

The opposite $\sV$-category $\bbX^\op$ has $\bbX^\op(x,y)=\bbX(y,x)$ for all $x,y\in\bbX_\ob$, with tensors and cotensors interchanged. The tensor product $\bbX\otimes\bbY$ of two $\sV$-categories has object set $\bbX_\ob\times\bbY_\ob$ and homs
\[
 (\bbX\otimes\bbY)((x,y),(x',y'))=\bbX(x,x')*\bbY(y,y')
\]
for all $x,x'\in\bbX_\ob$ and $y,y'\in\bbY_\ob$. A $\sV$-functor $F\colon\bbX\otimes\bbY\to\bbZ$ is called a \emph{$\sV$-bifunctor}. A map $F\colon\bbX_\ob\times\bbY_\ob\to\bbZ_\ob$ defines such a bifunctor if and only if $F(-,y)\colon\bbX\to\bbZ$ and $F(x,-)\colon\bbY\to\bbZ$ are $\sV$-functors for all $x\in\bbX_\ob$ and $y\in\bbY_\ob$~\cite[Example~2.2(5) and Lemma~3.1]{ShenTang2022}.

Let $Z$ be a set, regarded as a discrete $\sV$-category, and let $\bbB$ be a separated complete $\sV$-category with underlying lattice $B$. The power $\bbB^Z$ has as objects all maps $Z\to\bbB_\ob$, with $\bbB^Z(f,g)=\bw_{z\in Z}\bbB(f(z),g(z))$. It is separated and complete, with joins, meets, tensors and cotensors computed pointwise~\cite[Example~2.2(6) and Section~6]{ShenTang2022}. For each $z\in Z$, let $\operatorname{ev}_z\colon\bbB^Z\to\bbB$ be evaluation at $z$. For any $u\in\bbB_\ob$, define $\delta(z,u),\epsilon(z,u)\in\bbB^Z$ by
\[
 \delta(z,u)(z')=
 \begin{cases}
 u & \text{if }z'=z,\\
 \bot_B & \text{if }z'\ne z,
 \end{cases}
 \quad\text{and}\quad
 \epsilon(z,u)(z')=
 \begin{cases}
 u & \text{if }z'=z,\\
 \top_B & \text{if }z'\ne z.
 \end{cases}
\]
Then
\begin{equation}
\label{eq:power-evaluation}
 \delta(z,-)\dv\operatorname{ev}_z\dv\epsilon(z,-)
 \quad\text{and}\quad
 f=\bv_{z\in Z}\delta(z,f(z))=\bw_{z\in Z}\epsilon(z,f(z))
\end{equation}
for all $f\in\bbB^Z$.

For a separated complete $\sV$-category $\bbA$, the $\sV$-adjunctions $U\dv H\colon\bbA\to\bbB^Z$ and $K\dv D\colon\bbB^Z\to\bbA$ correspond, respectively, to families of $\sV$-adjunctions
\begin{equation}
\label{ff:eq:power-components}
 F(z,-)=U\delta(z,-)\dv\operatorname{ev}_z H=R(z,-)\quad\text{and}\quad L(z,-)=\operatorname{ev}_z K\dv D\epsilon(z,-)=G(z,-)
\end{equation}
indexed by $z\in Z$. Indeed, by~\eqref{eq:power-evaluation} and preservation of joins by $U$, we have
\[
 Uf=\bv_{z\in Z}F(z,f(z)),\quad Ha=(R(z,a))_{z\in Z}
\]
for all $f\in\bbB^Z$ and $a\in\bbA_\ob$. Dually,
\[
 Dg=\bw_{z\in Z}G(z,g(z)),\quad Ka=(L(z,a))_{z\in Z}
\]
for all $g\in\bbB^Z$ and $a\in\bbA_\ob$. Conversely, these formulas give
\[
 \bbA(Uf,a)=\bw_{z\in Z}\bbB(f(z),R(z,a))=\bbB^Z(f,Ha),
\]
and dually for $K\dv D$. Since $Z$ is discrete, $F,G\colon Z\otimes\bbB\to\bbA$ are $\sV$-bifunctors. For each $a\in\bbA_\ob$, $UHa$ is the join of all $F(z,u)$ below $a$, since $F(z,u)\le a$ if and only if $u\le R(z,a)$. Thus $U$ is surjective if and only if $F$ is $\vee$-dense or, equivalently, sup-dense, as each $F(z,-)$ preserves tensors. Dually, $D$ is surjective if and only if $G$ is $\wedge$-dense or, equivalently, inf-dense, as each $G(z,-)$ preserves cotensors.

\section{Representation theorems for fibres of fixed-point categories}
\label{sec:fibre-representations}

The three concept lattices in~\cite[Theorems~4.2, 5.4 and~5.7]{LaiShen2021} arise as individual fibres of fixed-point categories. To obtain representation theorems for these fibres, we first consider an arbitrary adjunction. Throughout this section, $q$ is a fixed object of $\CQ$.

\begin{proposition}
\label{prop:fibrewise-adjunction}
Let $F\dv G\colon\bbY\to\bbX$ be an adjunction between separated complete $\CQ$-categories. Then
\[
 (\FixOp(GF))_q=\FixOp(G_qF_q)
\]
as separated complete $\CQ_q$-categories.
\end{proposition}
\begin{proof}
Restricting $\bbY(Fx,y)=\bbX(x,Gy)$ to objects of type $q$ gives $F_q\dv G_q\colon\bbY_q\to\bbX_q$. Since $G_qF_qx=GFx$ for every $x\in\bbX_q$ and $\bbX$ is separated,
\[
 \bigl((\FixOp(GF))_q\bigr)_\ob
 =\{x\in\bbX_\ob\mid |x|=q,\ GFx=x\}
 =\bigl(\FixOp(G_qF_q)\bigr)_\ob.
\]
Both fixed-point categories inherit their homs from $\bbX_q$. Moreover, $\FixOp(GF)$ is separated and complete by Section~\ref{subsec:complete-q-categories}, and so is its $q$-fibre by Corollary~\ref{lem:complete-fibre}.
\end{proof}

For a $\CQ$-category $\bbX$, let $\bbX_q^\sharp$ and $\bbX_q^\flat$ be the discrete $\CQ_q$-categories with object sets
\[
 (\bbX_q^\sharp)_\ob=\{(x,u)\mid x\in\bbX_\ob,\ u\colon |x|\to q\}\quad\text{and}\quad(\bbX_q^\flat)_\ob=\{(x,v)\mid x\in\bbX_\ob,\ v\colon q\to |x|\}.
\]
Restricting the four $\CQ$-functors of~\cite[Section~7]{LaiShen2017} to the $q$-fibres gives the following $\CQ_q$-functors.
\[
 U_{\bbX},N_{\bbX}\colon\bbX_q^\sharp\to(\CP\bbX)_q,\quad U_{\bbX}(x,u)=u\circ\bbX(-,x),\quad N_{\bbX}(x,u)=u\qleft\bbX(x,-),
\]
\[
 U_{\bbX}^\dagger,N_{\bbX}^\dagger\colon\bbX_q^\flat\to(\CPd\bbX)_q,\quad U_{\bbX}^\dagger(x,v)=\bbX(x,-)\circ v,\quad N_{\bbX}^\dagger(x,v)=\bbX(-,x)\qright v.
\]

\begin{proposition}
\label{prop:fibre-generators}
For any $\CQ$-category $\bbX$, $U_{\bbX}$ and $N_{\bbX}^\dagger$ are sup-dense $\CQ_q$-functors, and $N_{\bbX}$ and $U_{\bbX}^\dagger$ are inf-dense $\CQ_q$-functors.
\end{proposition}
\begin{proof}
Write $\bbA=(\CP\bbX)_q$. For all $\mu\in\bbA$ and $z\in\bbX_q^\sharp$, the tensor and cotensor identities give
\[
 \bbA(U_{\bbX}z,\mu)\otimes U_{\bbX}z\le\mu\le\ct{\bbA(\mu,N_{\bbX}z)}{N_{\bbX}z}.
\]
For $z=(x,\mu(x))$, the distributor law $\mu\circ\bbX=\mu$ gives $U_{\bbX}z\le\mu\le N_{\bbX}z$, with equality at $x$ since $\id_{|x|}\le\bbX(x,x)$. Thus both $\bbA(U_{\bbX}z,\mu)$ and $\bbA(\mu,N_{\bbX}z)$ are at least $\id_q$. Since tensors are monotone and cotensors antitone in the scalar, the tensor above is at least $U_{\bbX}z$ and the cotensor at most $N_{\bbX}z$. Taking joins and meets pointwise gives
\[
 \mu=\bv_{x\in\bbX_\ob}U_{\bbX}(x,\mu(x))\le\bv_{z\in\bbX_q^\sharp}\bbA(U_{\bbX}z,\mu)\otimes U_{\bbX}z\le\mu,
\]
\[
 \mu=\bw_{x\in\bbX_\ob}N_{\bbX}(x,\mu(x))\ge\bw_{z\in\bbX_q^\sharp}\bigl(\ct{\bbA(\mu,N_{\bbX}z)}{N_{\bbX}z}\bigr)\ge\mu.
\]
Thus $U_{\bbX}$ is sup-dense by~\eqref{eq:sup-density}, and $N_{\bbX}$ is inf-dense by~\eqref{eq:inf-density}. Dually, for each $\lam\in(\CPd\bbX)_q$, the identities $\bbX\qright\lam=\lam=\bbX\circ\lam$ give
\[
 \lam=\bv_{x\in\bbX_\ob}N_{\bbX}^\dagger(x,\lam(x))=\bw_{x\in\bbX_\ob}U_{\bbX}^\dagger(x,\lam(x)),
\]
since the order in $(\CPd\bbX)_q$ is the reverse of the local order of distributors. The same argument with $z=(x,\lam(x))\in\bbX_q^\flat$ shows that $N_{\bbX}^\dagger$ is sup-dense and $U_{\bbX}^\dagger$ is inf-dense.
\end{proof}

As in~\cite[Proposition~7.5]{LaiShen2017}, the pointwise decompositions show that $U_{\bbX}$ and $N_{\bbX}^\dagger$ are $\vee$-dense and that $N_{\bbX}$ and $U_{\bbX}^\dagger$ are $\wedge$-dense in the respective underlying complete lattices. For all $\mu\in(\CP\bbX)_q$ and $(x,u)\in\bbX_q^\sharp$, residuation and $\mu\circ\bbX=\mu$ give
\begin{equation}
\label{eq:fibre-N-hom}
 (\CP\bbX)_q(\mu,N_{\bbX}(x,u))=(u\qleft\bbX(x,-))\qleft\mu=u\qleft(\mu\circ\bbX(x,-))=u\qleft\mu(x).
\end{equation}
Similarly, for all $\lam\in(\CPd\bbX)_q$ and $(x,v)\in\bbX_q^\flat$, residuation and the co-Yoneda lemma give
\begin{equation}
\label{eq:fibre-Udagger-hom}
 (\CPd\bbX)_q(\lam,U_{\bbX}^\dagger(x,v))=(\bbX(x,-)\circ v)\qright\lam=v\qright(\bbX(x,-)\qright\lam)=v\qright\lam(x).
\end{equation}

Each $\CQ$-distributor $\phi\colon\bbX\qrel\bbY$ induces a pair of adjoint $\CQ$-functors
\begin{equation*}
\tag{\thesection.i}\label{eq:isbell-adjunction}
\begin{tikzcd}[column sep=2.65em]
 \CP\bbX \arrow[r,shift left=.8ex,"{\phi_\uparrow}"] \arrow[r,phantom,"{\scriptstyle\bot}"{anchor=center,inner sep=0pt}] & \CPd\bbY \arrow[l,shift left=.8ex,"{\phi^\downarrow}"]
\end{tikzcd}
\end{equation*}
in $\QCat$, called the \emph{Isbell adjunction} (see~\cite[Proposition~4.1]{ShenZhang2013}), given by
\[
 \phi_\uparrow\mu=\phi\qleft\mu\quad\text{and}\quad\phi^\downarrow\lam=\lam\qright\phi
\]
for all $\mu\in\CP\bbX$ and $\lam\in\CPd\bbY$. Explicitly,
\[
 (\phi_\uparrow\mu)(y)=\bw_{x\in\bbX_\ob}\phi(x,y)\qleft\mu(x)\quad\text{and}\quad(\phi^\downarrow\lam)(x)=\bw_{y\in\bbY_\ob}\lam(y)\qright\phi(x,y)
\]
for all $x\in\bbX_\ob$ and $y\in\bbY_\ob$. The induced $\CQ$-closure operator $\phi^\downarrow\phi_\uparrow$ on $\CP\bbX$ gives rise to the separated complete $\CQ$-category
\[
 \CM_\phi=\FixOp(\phi^\downarrow\phi_\uparrow)=\{\mu\in\CP\bbX\mid\phi^\downarrow\phi_\uparrow\mu=\mu\}.
\]
Here we write $=$ in place of $\cong$ since $\CP\bbX$ is separated. The \emph{Kan adjunction} (see~\cite[Proposition~5.1]{ShenZhang2013}) induced by $\phi$ is the pair of adjoint $\CQ$-functors
\begin{equation*}
\tag{\thesection.ii}\label{eq:kan-adjunction}
\begin{tikzcd}[column sep=2.65em]
 \CP\bbY \arrow[r,shift left=.8ex,"{\phi^*}"] \arrow[r,phantom,"{\scriptstyle\bot}"{anchor=center,inner sep=0pt}] & \CP\bbX \arrow[l,shift left=.8ex,"{\phi_*}"]
\end{tikzcd}
\end{equation*}
given by
\[
 \phi^*\nu=\nu\circ\phi\quad\text{and}\quad\phi_*\mu=\mu\qleft\phi
\]
for all $\nu\in\CP\bbY$ and $\mu\in\CP\bbX$. Explicitly,
\[
 (\phi^*\nu)(x)=\bv_{y\in\bbY_\ob}\nu(y)\circ\phi(x,y)\quad\text{and}\quad(\phi_*\mu)(y)=\bw_{x\in\bbX_\ob}\mu(x)\qleft\phi(x,y)
\]
for all $x\in\bbX_\ob$ and $y\in\bbY_\ob$. The induced $\CQ$-closure operator $\phi_*\phi^*$ on $\CP\bbY$ gives rise to the separated complete $\CQ$-category
\[
 \CK_\phi=\FixOp(\phi_*\phi^*)=\{\nu\in\CP\bbY\mid\phi_*\phi^*\nu=\nu\}.
\]
Finally, $\phi$ induces the \emph{dual Kan adjunction} (see~\cite[Proposition~6.2.1]{Shen2014})
\begin{equation*}
\tag{\thesection.iii}\label{eq:dual-kan-adjunction}
\begin{tikzcd}[column sep=2.65em]
 \CPd\bbY \arrow[r,shift left=.8ex,"{\phi_\dagger}"] \arrow[r,phantom,"{\scriptstyle\bot}"{anchor=center,inner sep=0pt}] & \CPd\bbX \arrow[l,shift left=.8ex,"{\phi^\dagger}"]
\end{tikzcd}
\end{equation*}
given by
\[
 \phi_\dagger\lam=\phi\qright\lam\quad\text{and}\quad\phi^\dagger\kappa=\phi\circ\kappa
\]
for all $\lam\in\CPd\bbY$ and $\kappa\in\CPd\bbX$. Explicitly,
\[
 (\phi_\dagger\lam)(x)=\bw_{y\in\bbY_\ob}\phi(x,y)\qright\lam(y)\quad\text{and}\quad(\phi^\dagger\kappa)(y)=\bv_{x\in\bbX_\ob}\phi(x,y)\circ\kappa(x)
\]
for all $x\in\bbX_\ob$ and $y\in\bbY_\ob$. The induced $\CQ$-closure operator $\phi^\dagger\phi_\dagger$ on $\CPd\bbY$ gives rise to the separated complete $\CQ$-category
\[
 \CK^\dagger_\phi=\FixOp(\phi^\dagger\phi_\dagger)=\{\lam\in\CPd\bbY\mid\phi^\dagger\phi_\dagger\lam=\lam\}.
\]
For the corresponding polarity, axiality and dual axiality on preordered fuzzy sets, see~\cite[Proposition~4.17]{GutierrezGarciaLaiShen2018}.

Following~\cite[Sections~4 and~5]{LaiShen2021}, we restrict the adjunctions~\eqref{eq:isbell-adjunction}, \eqref{eq:kan-adjunction} and~\eqref{eq:dual-kan-adjunction} to the $q$-fibres and use the same symbols for the restricted functors. By Proposition~\ref{prop:fibrewise-adjunction}, the fixed-point $\CQ_q$-categories of the resulting adjunctions are
\[
 (\CM_\phi)_q,\quad (\CK_\phi)_q\quad\text{and}\quad(\CK^\dagger_\phi)_q,
\]
respectively. To see the role of the four functors in Proposition~\ref{prop:fibre-generators}, consider $F\dv G\colon\bbY\to\bbX$ as in Proposition~\ref{prop:fibrewise-adjunction}. Let $A,B$ be sets regarded as discrete $\CQ_q$-categories and $\bbZ$ a separated complete $\CQ_q$-category. Suppose that $U\colon A\to\bbX_q$ and $U'\colon A\to\bbZ$ are sup-dense, and $W\colon B\to\bbY_q$ and $W'\colon B\to\bbZ$ are inf-dense. By~\cite[Theorem~5.1]{LaiShen2017}, if
\[
 \bbY_q(F_qUa,Wb)=\bbZ(U'a,W'b)
\]
for all $a\in A$ and $b\in B$, then $\bbZ\cong\FixOp(G_qF_q)$. The order-theoretic version~\cite[Theorem~7.3]{LaiShen2017} assumes $\vee$-density of $U,U'$ and $\wedge$-density of $W,W'$. We give the isomorphisms explicitly below.

For the Isbell adjunction, the next theorem and its corollary give the fibre analogue of~\cite[Theorem~7.7]{LaiShen2017}. For all $(x,u)\in\bbX_q^\sharp$ and $(y,v)\in\bbY_q^\flat$, the Yoneda lemma gives $\phi_\uparrow U_{\bbX}(x,u)=(\phi\qleft\bbX(-,x))\qleft u=\phi(x,-)\qleft u$. Hence, by~\eqref{eq:fibre-Udagger-hom},
\begin{equation}
\label{eq:isbell-generator-hom}
 (\CPd\bbY)_q(\phi_\uparrow U_{\bbX}(x,u),U_{\bbY}^\dagger(y,v))=v\qright(\phi(x,y)\qleft u).
\end{equation}
This is~\cite[Proposition~7.6\textup{(1)}]{LaiShen2017} restricted to the $q$-fibre.

\begin{theorem}
\label{thm:fibre-isbell}
For any $\CQ$-distributor $\phi\colon\bbX\qrel\bbY$, a separated complete $\CQ_q$-category $\bbA$ is isomorphic to $(\CM_\phi)_q$ if and only if there exist a sup-dense $\CQ_q$-functor $F\colon\bbX_q^\sharp\to\bbA$ and an inf-dense $\CQ_q$-functor $G\colon\bbY_q^\flat\to\bbA$ such that
\[
 v\qright(\phi(x,y)\qleft u)=\bbA(F(x,u),G(y,v))
\]
for all $(x,u)\in\bbX_q^\sharp$ and $(y,v)\in\bbY_q^\flat$.
\end{theorem}
\begin{proof}
\emph{Necessity.} Write $\bbB=(\CM_\phi)_q$ and take $\bbA=\bbB$. By Section~\ref{subsec:complete-q-categories}, the codomain restrictions
\[
 \phi^\downarrow\phi_\uparrow\colon(\CP\bbX)_q\to\bbB\quad\text{and}\quad\phi^\downarrow\colon(\CPd\bbY)_q\to\bbB
\]
are respectively left adjoint to the inclusion of $\bbB$ and right adjoint to the restriction of $\phi_\uparrow$ to $\bbB$. Both are surjective since $\mu=\phi^\downarrow\phi_\uparrow\mu$ for every $\mu\in\bbB$. Put
\[
 F_\phi=\phi^\downarrow\phi_\uparrow U_{\bbX}\quad\text{and}\quad G_\phi=\phi^\downarrow U_{\bbY}^\dagger.
\]
Postcomposition with a surjective left adjoint preserves sup-density. Dually, postcomposition with a surjective right adjoint preserves inf-density~\cite[Corollary~4.13]{LaiShen2017}. Hence $F_\phi\colon\bbX_q^\sharp\to\bbB$ is sup-dense and $G_\phi\colon\bbY_q^\flat\to\bbB$ is inf-dense by Proposition~\ref{prop:fibre-generators}. By reflection, adjunction and~\eqref{eq:isbell-generator-hom},
\[
 \bbB(F_\phi(x,u),G_\phi(y,v))=(\CPd\bbY)_q(\phi_\uparrow U_{\bbX}(x,u),U_{\bbY}^\dagger(y,v))=v\qright(\phi(x,y)\qleft u).
\]

\emph{Sufficiency.} By~\eqref{eq:isbell-generator-hom} and the assumed hom equality, $\bbA(Fz,Gw)=\bbB(F_\phi z,G_\phi w)$ for all $z\in\bbX_q^\sharp$ and $w\in\bbY_q^\flat$. For each $a\in\bbA_\ob$, put
\[
 Ha=\bv_{z\in\bbX_q^\sharp}\bbA(Fz,a)\otimes_{\bbB}F_\phi z.
\]
By~\eqref{eq:fibre-joins-meets}, the tensor identity and~\eqref{eq:sup-density} for $F$,
\[
 \bbB(Ha,G_\phi w)=\bw_{z\in\bbX_q^\sharp}\bbB(F_\phi z,G_\phi w)\qleft\bbA(Fz,a)=\bbA(a,Gw).
\]
Since $G$ and $G_\phi$ are inf-dense, applying~\eqref{eq:inf-density} twice gives $\bbB(Ha,Hb)=\bbA(a,b)$ for all $a,b\in\bbA_\ob$. Thus $H\colon\bbA\to\bbB$ is a fully faithful $\CQ_q$-functor. Interchanging $(F,G)$ and $(F_\phi,G_\phi)$ gives a $\CQ_q$-functor $K\colon\bbB\to\bbA$ with $\bbA(Kb,Gw)=\bbB(b,G_\phi w)$ for all $b\in\bbB_\ob$ and $w\in\bbY_q^\flat$. By~\eqref{eq:inf-density} and separatedness, $\bbA(a,G-)$ determines $a$ and $\bbB(b,G_\phi-)$ determines $b$. Hence $KH=\id_{\bbA}$ and $HK=\id_{\bbB}$. Taking $a=Fz$ in the last display gives $HFz=F_\phi z$ since $\bbA(Fz,Gw)=\bbB(F_\phi z,G_\phi w)$ for all $w$. Taking $a=Gw$ in the definition of $H$ gives $HGw=G_\phi w$ by the same hom equality and~\eqref{eq:sup-density} for $F_\phi$. Hence
\begin{equation}
\label{eq:isbell-fibre-iso}
 HF=\phi^\downarrow\phi_\uparrow U_{\bbX}\quad\text{and}\quad HG=\phi^\downarrow U_{\bbY}^\dagger.\qedhere
\end{equation}
\end{proof}

\begin{corollary}
\label{cor:fibre-density}
Let $\bbA$ be a separated complete $\CQ_q$-category and let $F\colon\bbX_q^\sharp\to\bbA$ and $G\colon\bbY_q^\flat\to\bbA$ be $\CQ_q$-functors satisfying the hom equality in Theorem~\ref{thm:fibre-isbell}. Then the following conditions are equivalent.
\begin{enumerate}
\item $F$ is sup-dense and $G$ is inf-dense.
\item $F$ is $\vee$-dense and $G$ is $\wedge$-dense.
\end{enumerate}
\end{corollary}
\begin{proof}
Suppose that \textup{(i)} holds and let $H$ be the isomorphism in the proof of Theorem~\ref{thm:fibre-isbell}. Apply the left adjoint $H^{-1}\phi^\downarrow\phi_\uparrow$ to the join decomposition of $Ha$ and the right adjoint $H^{-1}\phi^\downarrow$ to the meet decomposition of $\phi_\uparrow Ha$ in Proposition~\ref{prop:fibre-generators}. The former preserves joins and the latter preserves meets. Since $\phi^\downarrow\phi_\uparrow Ha=Ha$, \eqref{eq:isbell-fibre-iso} gives, for all $a\in\bbA_\ob$,
\[
 a=\bv_{x\in\bbX_\ob}F(x,(Ha)(x))=\bw_{y\in\bbY_\ob}G(y,(\phi_\uparrow Ha)(y)).
\]
Thus \textup{(ii)} holds. Conversely, $\vee$-density implies sup-density and $\wedge$-density implies inf-density by Section~\ref{subsec:complete-q-categories}.
\end{proof}

For the Kan adjunction, the following theorem and its corollary give the fibre analogue of~\cite[Theorem~7.8]{LaiShen2017}. For all $(y,v)\in\bbY_q^\sharp$ and $(x,u)\in\bbX_q^\sharp$, we have
\[
 \phi^*U_{\bbY}(y,v)=v\circ\bbY(-,y)\circ\phi=v\circ\phi(-,y).
\]
Hence, by~\eqref{eq:fibre-N-hom} and residuation,
\begin{equation}
\label{eq:kan-generator-hom}
 (\CP\bbX)_q(\phi^*U_{\bbY}(y,v),N_{\bbX}(x,u))=(u\qleft\phi(x,y))\qleft v=u\qleft(v\circ\phi(x,y)).
\end{equation}
This is~\cite[Proposition~7.6\textup{(2)}]{LaiShen2017} restricted to the $q$-fibre.

\begin{theorem}
\label{thm:fibre-kan}
For any $\CQ$-distributor $\phi\colon\bbX\qrel\bbY$, a separated complete $\CQ_q$-category $\bbA$ is isomorphic to $(\CK_\phi)_q$ if and only if there exist a sup-dense $\CQ_q$-functor $F\colon\bbY_q^\sharp\to\bbA$ and an inf-dense $\CQ_q$-functor $G\colon\bbX_q^\sharp\to\bbA$ such that
\[
 u\qleft(v\circ\phi(x,y))=\bbA(F(y,v),G(x,u))
\]
for all $(y,v)\in\bbY_q^\sharp$ and $(x,u)\in\bbX_q^\sharp$.
\end{theorem}
\begin{proof}
\emph{Necessity.} Write $\bbB=(\CK_\phi)_q$ and take $\bbA=\bbB$. Put
\[
 F_\phi=\phi_*\phi^*U_{\bbY}\quad\text{and}\quad G_\phi=\phi_*N_{\bbX}.
\]
By Proposition~\ref{prop:fibre-generators}, $U_{\bbY}$ is sup-dense and $N_{\bbX}$ is inf-dense. Since $\phi_*\phi^*\colon(\CP\bbY)_q\to\bbB$ is a surjective left adjoint and $\phi_*\colon(\CP\bbX)_q\to\bbB$ is a surjective right adjoint, $F_\phi$ is sup-dense and $G_\phi$ is inf-dense. By reflection, adjunction and~\eqref{eq:kan-generator-hom},
\[
\begin{aligned}
 \bbB(F_\phi(y,v),G_\phi(x,u))
 &=(\CP\bbY)_q(U_{\bbY}(y,v),\phi_*N_{\bbX}(x,u))\\
 &=(\CP\bbX)_q(\phi^*U_{\bbY}(y,v),N_{\bbX}(x,u))\\
 &=u\qleft(v\circ\phi(x,y)).
\end{aligned}
\]

\emph{Sufficiency.} By the assumed hom equality,
\[
 \bbA(F(y,v),G(x,u))=\bbB(F_\phi(y,v),G_\phi(x,u)).
\]
The same construction as in the proof of Theorem~\ref{thm:fibre-isbell} gives a $\CQ_q$-isomorphism $H\colon\bbA\to\bbB$ with
\begin{equation}
\label{eq:kan-fibre-iso}
 HF=\phi_*\phi^*U_{\bbY}\quad\text{and}\quad HG=\phi_*N_{\bbX}.\qedhere
\end{equation}
\end{proof}

\begin{corollary}
\label{cor:fibre-density-P}
Let $\bbA$ be a separated complete $\CQ_q$-category and let $F\colon\bbY_q^\sharp\to\bbA$ and $G\colon\bbX_q^\sharp\to\bbA$ be $\CQ_q$-functors satisfying the hom equality in Theorem~\ref{thm:fibre-kan}. Then the following conditions are equivalent.
\begin{enumerate}
\item $F$ is sup-dense and $G$ is inf-dense.
\item $F$ is $\vee$-dense and $G$ is $\wedge$-dense.
\end{enumerate}
\end{corollary}
\begin{proof}
Suppose that \textup{(i)} holds and let $H$ be the isomorphism in the proof of Theorem~\ref{thm:fibre-kan}. Apply the left adjoint $H^{-1}\phi_*\phi^*$ to the join decomposition of $Ha$ and the right adjoint $H^{-1}\phi_*$ to the meet decomposition of $\phi^*Ha$ in Proposition~\ref{prop:fibre-generators}. Since $\phi_*\phi^*Ha=Ha$, \eqref{eq:kan-fibre-iso} gives, for all $a\in\bbA_\ob$,
\[
 a=\bv_{y\in\bbY_\ob}F(y,(Ha)(y))=\bw_{x\in\bbX_\ob}G(x,(\phi^*Ha)(x)).
\]
Thus \textup{(ii)} holds. The converse follows as in Corollary~\ref{cor:fibre-density}.
\end{proof}

We now consider the dual Kan adjunction. For all $(y,v)\in\bbY_q^\flat$ and $(x,u)\in\bbX_q^\flat$, we have
\[
 \phi_\dagger N_{\bbY}^\dagger(y,v)=\phi\qright(\bbY(-,y)\qright v)=(\bbY(-,y)\circ\phi)\qright v=\phi(-,y)\qright v.
\]
Hence, by~\eqref{eq:fibre-Udagger-hom} and residuation,
\begin{equation}
\label{eq:dual-kan-generator-hom}
 (\CPd\bbX)_q(\phi_\dagger N_{\bbY}^\dagger(y,v),U_{\bbX}^\dagger(x,u))=u\qright(\phi(x,y)\qright v)=(\phi(x,y)\circ u)\qright v.
\end{equation}

\begin{theorem}
\label{thm:fibre-dual-kan}
For any $\CQ$-distributor $\phi\colon\bbX\qrel\bbY$, a separated complete $\CQ_q$-category $\bbA$ is isomorphic to $(\CK^\dagger_\phi)_q$ if and only if there exist a sup-dense $\CQ_q$-functor $F\colon\bbY_q^\flat\to\bbA$ and an inf-dense $\CQ_q$-functor $G\colon\bbX_q^\flat\to\bbA$ such that
\[
 (\phi(x,y)\circ u)\qright v=\bbA(F(y,v),G(x,u))
\]
for all $(y,v)\in\bbY_q^\flat$ and $(x,u)\in\bbX_q^\flat$.
\end{theorem}
\begin{proof}
Argue as in Theorem~\ref{thm:fibre-kan}, using $\phi_\dagger\dv\phi^\dagger$ in place of $\phi^*\dv\phi_*$. By Proposition~\ref{prop:fibre-generators}, $N_{\bbY}^\dagger$ and $U_{\bbX}^\dagger$ play the roles of $U_{\bbY}$ and $N_{\bbX}$, respectively, and~\eqref{eq:dual-kan-generator-hom} replaces~\eqref{eq:kan-generator-hom}. In particular, the resulting $\CQ_q$-isomorphism $H\colon\bbA\to(\CK^\dagger_\phi)_q$ satisfies
\begin{equation}
\label{eq:dual-kan-fibre-iso}
 HF=\phi^\dagger\phi_\dagger N_{\bbY}^\dagger\quad\text{and}\quad HG=\phi^\dagger U_{\bbX}^\dagger.\qedhere
\end{equation}
\end{proof}

\begin{corollary}
\label{cor:fibre-density-O}
Let $\bbA$ be a separated complete $\CQ_q$-category and let $F\colon\bbY_q^\flat\to\bbA$ and $G\colon\bbX_q^\flat\to\bbA$ be $\CQ_q$-functors satisfying the hom equality in Theorem~\ref{thm:fibre-dual-kan}. Then the following conditions are equivalent.
\begin{enumerate}
\item $F$ is sup-dense and $G$ is inf-dense.
\item $F$ is $\vee$-dense and $G$ is $\wedge$-dense.
\end{enumerate}
\end{corollary}
\begin{proof}
Suppose that \textup{(i)} holds and let $H$ be the isomorphism in the proof of Theorem~\ref{thm:fibre-dual-kan}. As in the proof of Corollary~\ref{cor:fibre-density-P}, Proposition~\ref{prop:fibre-generators} and~\eqref{eq:dual-kan-fibre-iso} give, for all $a\in\bbA_\ob$,
\[
 a=\bv_{y\in\bbY_\ob}F(y,(Ha)(y))=\bw_{x\in\bbX_\ob}G(x,(\phi_\dagger Ha)(x)).
\]
Thus \textup{(ii)} holds. The converse follows as in Corollary~\ref{cor:fibre-density}.
\end{proof}

\begin{remark}
\label{rem:kan-relative-pseudocomplement}
Theorem~\ref{thm:fibre-kan} can also be obtained from Theorem~\ref{thm:fibre-isbell} by means of the relative pseudo-complement of $\phi$. Following~\cite[Sections~6.2 and~6.3]{LaiShen2017}, let $\CR\bbX$ be the full $\CQ$-subcategory of $\CP\bbX$ consisting of all presheaves of the form
\[
 \nu_x^a=a\qleft\bbX(x,-)
\]
for $x\in\bbX_\ob$ and $a\colon |x|\to p$, where $p\in\CQ_\ob$. Define the $\CQ$-distributor $\bbX^\tr\colon\bbX\qrel\CR\bbX$ by $\bbX^\tr(-,\nu)=\nu$. The relative pseudo-complement of $\phi$ is given by
\[
 \phi^\tr=\bbX^\tr\qleft\phi\colon\bbY\qrel\CR\bbX.
\]
By~\cite[Proposition~6.12]{LaiShen2017},
\[
 (\bbX^\tr\qleft\mu)\qright\bbX^\tr=\mu
\]
for all $\mu\in\CP\bbX$. Hence, for all $\nu\in\CP\bbY$, the interchange identity gives
\[
\begin{aligned}
 (\phi^\tr)^\downarrow(\phi^\tr)_\uparrow\nu
 &=(\phi^\tr\qleft\nu)\qright\phi^\tr\\
 &=\bigl((\bbX^\tr\qleft(\nu\circ\phi))\qright\bbX^\tr\bigr)\qleft\phi\\
 &=(\nu\circ\phi)\qleft\phi\\
 &=\phi_*\phi^*\nu.
\end{aligned}
\]
Thus $\CK_\phi=\CM_{\phi^\tr}$ (cf.~\cite[Theorem~6.14]{LaiShen2017}).

Moreover, $\phi^\tr(-,\nu_x^a)=a\qleft\phi(x,-)$ by~\cite[Lemma~6.13\textup{(2)}]{LaiShen2017}. Hence,
\[
\begin{aligned}
 w\qright\bigl(\phi^\tr(y,\nu_x^a)\qleft v\bigr)
 &=w\qright\bigl((a\qleft\phi(x,y))\qleft v\bigr)\\
 &=(w\qright a)\qleft\bigl(v\circ\phi(x,y)\bigr)
\end{aligned}
\]
for all $(y,v)\in\bbY_q^\sharp$ and $(\nu_x^a,w)\in(\CR\bbX)_q^\flat$. Given a sup-dense $\CQ_q$-functor $F\colon\bbY_q^\sharp\to\bbA$, the functors $\widetilde G$ and $G$ satisfying the hom equalities in Theorem~\ref{thm:fibre-isbell} for $\phi^\tr$ and Theorem~\ref{thm:fibre-kan} for $\phi$, respectively, correspond via
\[
 \widetilde G(\nu_x^a,w)=G(x,w\qright a)\quad\text{and}\quad G(x,u)=\widetilde G(\nu_x^u,\id_q).
\]
By sup-density of $F$ and separatedness of $\bbA$, $\bbA(F-,b)$ determines $b$. Together with $\id_q\qright u=u$, this shows that the assignments are well defined and mutually inverse. The two functors have the same image and hence are inf-dense simultaneously.
\end{remark}

\section{Representation theorems via multi-adjoint frames}
\label{sec:multi-adjoint-representations}

Recall that a \emph{multi-adjoint frame}~\cite{Medina2009,LaiShen2021} is a tuple
\[
 \mathcal L=(L_1,L_2,P,(\conj_i,\implone^i,\impltwo_i)_{i\in I}),
\]
where $L_1,L_2,P$ are complete lattices and $(\conj_i,\implone^i,\impltwo_i)$ is an adjoint triple with respect to $L_1,L_2,P$ for each $i\in I$. Explicitly, the maps
\[
 \conj_i\colon L_1\times L_2\to P,\quad
 \implone^i\colon P\times L_2\to L_1,\quad
 \impltwo_i\colon P\times L_1\to L_2
\]
satisfy
\[
 x\conj_i y\le z
 \iff x\le z\implone^i y
 \iff y\le z\impltwo_i x
\]
for all $x\in L_1$, $y\in L_2$ and $z\in P$. Here we allow $I$ to be an arbitrary set. Each $\conj_i$ preserves arbitrary joins in each variable and uniquely determines the two implications. Thus we simply write $\mathcal L=(L_1,L_2,P,(\conj_i)_{i\in I})$. We call such a frame a \emph{formal frame} to distinguish it from the property-oriented and object-oriented frames considered below. For each $i\in I$ and $p\in P$, the adjoint triple $(\conj_i,\implone^i,\impltwo_i)$ induces an adjunction
\[
 p\impltwo_i-\dv p\implone^i-\colon L_2^\op\to L_1,
\]
since, for all $x\in L_1$ and $y\in L_2$,
\[
 p\impltwo_i x\le_{L_2^\op}y\iff x\conj_i y\le p\iff x\le p\implone^i y.
\]

Let $\sV=(V,*,e)$ be a commutative unital quantale. To extend the above adjunctions to $\sV$-categories, we equip $L_1$ and $L_2$ with separated complete $\sV$-category structures $\bbL_1$ and $\bbL_2$ inducing their given orders, while $P$ remains an ordinary complete lattice. For $j=1,2$, we write $s\cdot u=s\otimes_{\bbL_j}u$ for the $V$-action on $L_j$ given by Proposition~\ref{prop:modules}.

\begin{definition}
\label{def:balanced-frame}
A multi-adjoint frame $\mathcal L$ equipped with the above $\sV$-category structures is said to be \emph{balanced over $\sV$} if
\begin{equation}
\label{eq:balance}
 (s\cdot x)\conj_i y=x\conj_i(s\cdot y)
\end{equation}
for all $i\in I$, $s\in V$, $x\in L_1$ and $y\in L_2$.
\end{definition}

We first extend the construction of~\cite[Proposition~3.3]{LaiShen2021} by replacing the endomorphism quantale at $0$ with $\sV$. In the following three constructions, the unit laws and the absorption of bottom arrows determine the remaining composites, and~\eqref{eq:residuation} determines the remaining implications. Formulas independent of $i$ apply also when $I$ is empty.

\begin{proposition}
\label{prop:special-quantaloid}
Each multi-adjoint frame $\mathcal L$ balanced over $\sV$ gives rise to a quantaloid $\CQ_{\CL,\sV}^{\mathrm F}$ with the following data.
\begin{itemize}[beginpenalty=10000]
\item Its object set is $(\CQ_{\CL,\sV}^{\mathrm F})_\ob=\{-1,0\}\amalg I$.
\item $\CQ_{\CL,\sV}^{\mathrm F}(-1,0)=L_1$, $\CQ_{\CL,\sV}^{\mathrm F}(0,i)=L_2$ and $\CQ_{\CL,\sV}^{\mathrm F}(-1,i)=P$ for all $i\in I$.
\item The endomorphism quantale at $0$ is $\sV$, with $\id_0=e$, and $\CQ_{\CL,\sV}^{\mathrm F}(r,r)=\{\bot_{r,r}<\id_r\}$ for every object $r\ne 0$. All remaining hom-sets are singletons.
\item Compositions in $\CQ_{\CL,\sV}^{\mathrm F}$ are given by
\begin{equation}
\label{eq:Q-composition}
 v\circ u=u\conj_i v,\quad s\circ u=s\cdot u,\quad
 v\circ s=s\cdot v,\quad s\circ t=s*t
\end{equation}
for all $i\in I$, $u\in\CQ_{\CL,\sV}^{\mathrm F}(-1,0)=L_1$, $v\in\CQ_{\CL,\sV}^{\mathrm F}(0,i)=L_2$ and $s,t\in\CQ_{\CL,\sV}^{\mathrm F}(0,0)=V$.
\item The left and right implications in $\CQ_{\CL,\sV}^{\mathrm F}$ are given by
\[
 p\qleft u=p\impltwo_i u,\quad v\qright p=p\implone^i v,\quad
 u'\qleft u=\bbL_1(u,u'),\quad v\qright v'=\bbL_2(v,v')
\]
for all $i\in I$, $u,u'\in\CQ_{\CL,\sV}^{\mathrm F}(-1,0)=L_1$, $v,v'\in\CQ_{\CL,\sV}^{\mathrm F}(0,i)=L_2$ and $p\in\CQ_{\CL,\sV}^{\mathrm F}(-1,i)=P$. For each $s\in\CQ_{\CL,\sV}^{\mathrm F}(0,0)=V$, $s\qright-$ and $-\qleft s$ are given by cotensor with $s$ in $\bbL_1$ and $\bbL_2$, respectively. Both coincide with $s\ra-$ on $V$.
\end{itemize}
\end{proposition}
\begin{proof}
Since $e\cdot u=u$ and $e\cdot v=v$, $e$ is the identity at $0$. Each $\conj_i$, the $V$-actions and $*$ preserve arbitrary joins in each variable, so composition does as well. By commutativity of $*$ and the action laws, associativity reduces to
\[
 v\circ(s\circ u)=(s\cdot u)\conj_i v=u\conj_i(s\cdot v)=(v\circ s)\circ u,
\]
where the middle equality is precisely~\eqref{eq:balance}. The implications follow from~\eqref{eq:residuation}. Indeed, by~\eqref{eq:module-hom} and the cotensor identities,
\[
 s\circ u\le u'\iff s\le\bbL_1(u,u')\iff u\le\ct[\bbL_1]{s}{u'},
\]
\[
 v\circ s\le v'\iff s\le\bbL_2(v,v')\iff v\le\ct[\bbL_2]{s}{v'}.
\]
The remaining formulas follow from the adjoint triples and the quantale structure of $\sV$.
\end{proof}

\begin{proposition}
\label{prop:balance-formal}
A multi-adjoint frame $\mathcal L$ is balanced over $\sV$ if and only if
\[
 p\impltwo_i-\dv p\implone^i-\colon\bbL_2^\op\to\bbL_1
\]
in $\sV\text{-}\Cat$ for all $i\in I$ and $p\in P$.
\end{proposition}
\begin{proof}
By Section~\ref{subsec:v-categories}, the underlying adjunction lifts to a $\sV$-adjunction if and only if its left adjoint $p\impltwo_i-$ preserves tensors. Since tensors in $\bbL_2^\op$ are cotensors in $\bbL_2$, this amounts to
\[
 p\impltwo_i(s\cdot u)=\ct[\bbL_2]{s}{(p\impltwo_i u)}
\]
for all $s\in V$ and $u\in L_1$. Now, for all $v\in L_2$,
\[
 v\le p\impltwo_i(s\cdot u)\iff (s\cdot u)\conj_i v\le p,
\]
\[
 v\le\ct[\bbL_2]{s}{(p\impltwo_i u)}\iff s\cdot v\le p\impltwo_i u\iff u\conj_i(s\cdot v)\le p.
\]
Thus the tensor identity holds for all $i\in I$ and $p\in P$ if and only if $(s\cdot u)\conj_i v$ and $u\conj_i(s\cdot v)$ have the same upper bounds in $P$, i.e., if and only if~\eqref{eq:balance} holds.
\end{proof}

In particular, for a balanced multi-adjoint frame $\mathcal L$, the interchange identity in $\CQ_{\CL,\sV}^{\mathrm F}$ gives
\begin{equation}
\label{rep:eq:interchange}
 \bbL_1(u,p\implone^i v)=(v\qright p)\qleft u=v\qright(p\qleft u)=\bbL_2(v,p\impltwo_i u)
\end{equation}
for all $i\in I$, $u\in L_1$, $v\in L_2$ and $p\in P$.

Recall that a \emph{context} $(X,Y,\phi)$ of a formal frame $\mathcal L$ consists of a $P$-valued relation $\phi\colon X\times Y\to P$ together with a type map $|-|\colon Y\to I$, where $X$ and $Y$ are the sets of attributes and objects, respectively. In all three cases we follow~\cite{LaiShen2021} and use the same index $|y|$ throughout column $y$. For a convention allowing the index to depend on the pair $(x,y)$, see~\cite[Definition~3]{CornejoMedinaRamirez2018}. Suppose that $\mathcal L$ is balanced over $\sV$. Putting $|x|=-1$ for all $x\in X$, we may regard $X$ and $Y$ as discrete $\CQ_{\CL,\sV}^{\mathrm F}$-categories. Since
\[
 \CQ_{\CL,\sV}^{\mathrm F}(|x|,|y|)=\CQ_{\CL,\sV}^{\mathrm F}(-1,|y|)=P
\]
for all $x\in X$ and $y\in Y$, the context determines a $\CQ_{\CL,\sV}^{\mathrm F}$-distributor $\phi\colon X\qrel Y$, denoted by the same symbol (cf.~\cite[Proposition~3.4]{LaiShen2021}). Since $X$ and $Y$ are discrete, a presheaf on $X$ of type $0$ is precisely a map $f\colon X\to L_1$, and a copresheaf on $Y$ of type $0$ is precisely a map $g\colon Y\to L_2$. Moreover, by Proposition~\ref{prop:special-quantaloid},
\begin{equation}
\label{rep:eq:fibre-homs}
\begin{aligned}
 (\CP X)_0(f,h)&=\bw_{x\in X}h(x)\qleft f(x)=\bw_{x\in X}\bbL_1(f(x),h(x)),\\
 (\CPd Y)_0(g,k)&=\bw_{y\in Y}k(y)\qright g(y)=\bw_{y\in Y}\bbL_2(k(y),g(y))
\end{aligned}
\end{equation}
for all $f,h\in L_1^X$ and $g,k\in L_2^Y$. Thus, in $\sV\text{-}\Cat$,
\[
 (\CP X)_0=\bbL_1^X\quad\text{and}\quad(\CPd Y)_0=(\bbL_2^\op)^Y.
\]
Restricting the Isbell adjunction~\eqref{eq:isbell-adjunction} induced by $\phi$ to the $0$-fibres gives the $\sV$-adjunction
\[
\begin{tikzcd}[column sep=2.65em]
 \bbL_1^X \arrow[r,shift left=.8ex,"{\phi_\uparrow}"] \arrow[r,phantom,"{\scriptstyle\bot}"{anchor=center,inner sep=0pt}] & (\bbL_2^\op)^Y \arrow[l,shift left=.8ex,"{\phi^\downarrow}"]
\end{tikzcd}
\]
given by
\begin{equation}
\label{rep:eq:formal-fibre-isbell}
 (\phi_\uparrow f)(y)=\bw_{x\in X}\big(\phi(x,y)\impltwo_{|y|}f(x)\big)\quad\text{and}\quad
 (\phi^\downarrow g)(x)=\bw_{y\in Y}\big(\phi(x,y)\implone^{|y|}g(y)\big)
\end{equation}
for all $f\in L_1^X$, $g\in L_2^Y$, $x\in X$ and $y\in Y$, where the meets are taken in $L_2$ and $L_1$, respectively. On the underlying lattices, $\phi_\uparrow$ and $\phi^\downarrow$ coincide with the operators $\downarrow$ and $\uparrow$ of~\cite[Proposition~7]{Medina2009}, respectively.

\begin{remark}
\label{rem:multi-adjoint-concepts}
Following~\cite[Section~5.4]{Shen2014}, let $\bbC_\phi$ be the $\sV$-category of multi-adjoint concepts of $(X,Y,\phi)$, with object set
\[
 (\bbC_\phi)_\ob=\{(f,g)\in L_1^X\times L_2^Y\mid \phi_\uparrow f=g,\ \phi^\downarrow g=f\}
\]
and homs
\begin{equation}
\label{rep:eq:pairs}
 \bbC_\phi((f,g),(h,k))=\bbL_1^X(f,h)=(\bbL_2^\op)^Y(g,k).
\end{equation}
The last equality follows from $\phi_\uparrow\dv\phi^\downarrow$ since $g=\phi_\uparrow f$ and $h=\phi^\downarrow k$. The first projection $\bbC_\phi\to(\CM_\phi)_0$, $(f,g)\mapsto f$, is a $\sV$-isomorphism with inverse $f\mapsto(f,\phi_\uparrow f)$. In particular, $(f,g)\le(h,k)$ if and only if $f\le h$, or equivalently, $k\le g$. This order is dual to that of~\cite[Definition~8]{Medina2009}.
\end{remark}

Throughout this section and the next, we regard $X\times L_1$ and $Y\times L_2$ as discrete $\sV$-categories.

\begin{theorem}
\label{rep:thm:representation}
Let $(X,Y,\phi)$ be a context of a balanced formal frame $\mathcal L$ over $\sV$. A separated complete $\sV$-category $\bbA$ is isomorphic to $(\CM_\phi)_0$ if and only if there exist a sup-dense $\sV$-functor $F\colon X\times L_1\to\bbA$ and an inf-dense $\sV$-functor $G\colon Y\times L_2\to\bbA$ such that
\begin{equation}
\label{rep:eq:target-mixed}
 \bbA(F(x,u),G(y,v))=\bbL_1(u,\phi(x,y)\implone^{|y|}v)=\bbL_2(v,\phi(x,y)\impltwo_{|y|}u)
\end{equation}
for all $x\in X$, $y\in Y$, $u\in L_1$ and $v\in L_2$.
\end{theorem}
\begin{proof}
Since $\CQ_{\CL,\sV}^{\mathrm F}(-1,0)=L_1$ and $\CQ_{\CL,\sV}^{\mathrm F}(0,|y|)=L_2$ for all $y\in Y$, we have $X_0^\sharp=X\times L_1$ and $Y_0^\flat=Y\times L_2$ as discrete $\sV$-categories. Moreover, by~\eqref{rep:eq:interchange},
\[
 v\qright(\phi(x,y)\qleft u)=\bbL_1(u,\phi(x,y)\implone^{|y|}v)=\bbL_2(v,\phi(x,y)\impltwo_{|y|}u).
\]
The conclusion now follows from Theorem~\ref{thm:fibre-isbell} with $q=0$.
\end{proof}

Under condition~\eqref{rep:eq:target-mixed}, sup-density of $F$ and inf-density of $G$ are jointly equivalent to $\vee$-density of $F$ and $\wedge$-density of $G$ by Corollary~\ref{cor:fibre-density}. The same holds for the property-oriented and object-oriented cases below by Corollaries~\ref{cor:fibre-density-P} and~\ref{cor:fibre-density-O}, respectively. By~\eqref{eq:module-hom} and~\eqref{eq:balance}, condition~\eqref{rep:eq:target-mixed} is equivalent to
\[
 s\le\bbA(F(x,u),G(y,v))\iff (s\cdot u)\conj_{|y|}v\le\phi(x,y)\iff u\conj_{|y|}(s\cdot v)\le\phi(x,y)
\]
for all $s\in V$, $x\in X$, $y\in Y$, $u\in L_1$ and $v\in L_2$.

\begin{remark*}
In a multi-adjoint context, $P$ is the lattice of truth values of the relation, whereas the two components of a concept take values in $L_1$ and $L_2$, respectively. By Proposition~\ref{prop:balance-formal}, the balance condition ensures that the adjunctions induced by each $p\in P$ lift to $\sV$-adjunctions without requiring a $V$-action on $P$. If $P$ is also equipped with a separated complete $\sV$-category structure $\bbP$, the given adjoint triples form two-variable $\sV$-adjunctions~\cite[Definition~3.3]{ShenTang2022} if and only if
\begin{equation}
\label{eq:output-action}
 \bbP(u\conj_i v,p)=\bbL_1(u,p\implone^i v)=\bbL_2(v,p\impltwo_i u)
\end{equation}
for all $i\in I$, $u\in L_1$, $v\in L_2$ and $p\in P$. The last equality already follows from~\eqref{rep:eq:interchange}.
\end{remark*}

\begin{example}
\label{ex:no-output-action}
Let $\sV=([0,1],*,1)$ be the \L{}ukasiewicz quantale, with $s*t=\max\{0,s+t-1\}$. Take $\bbL_1=\bbL_2=\sV$, $P=\two$ and define $u\conj v=1$ if $u*v>0$ and $u\conj v=0$ otherwise. This operation preserves arbitrary joins in each variable and is balanced. Yet $\two$ admits no $V$-action. Indeed, $1=1\cdot1=\bv_{s<1}s\cdot1$ would give $s\cdot1=1$ for some $s<1$, whence $s^n\cdot1=1$ for all $n\ge1$. This contradicts $s^n=\max\{0,ns-(n-1)\}=0$ for large $n$ and $0\cdot1=0$. Thus requiring a $V$-action on $P$ would exclude even some balanced frames with Boolean-valued contexts.
\end{example}

\begin{remark}
\label{rem:two-variable-isbell}
For any balanced formal frame over $\sV$, all the adjunctions~\eqref{rep:eq:formal-fibre-isbell} arise from a single two-variable $\sV$-adjunction. Put $J=I\times P$ and $\bbZ=(\sV^J)^\op$. By~\eqref{rep:eq:interchange}, we may define $B\colon\bbL_2\otimes\bbL_1\to\bbZ$ by
\[
 B(v,u)(i,p)=\bbL_1(u,p\implone^i v)=\bbL_2(v,p\impltwo_i u)
\]
for all $v\in L_2$, $u\in L_1$ and $(i,p)\in J$. For any $z\in\bbZ$, the cotensor identity and~\eqref{eq:fibre-joins-meets} give
\[
\begin{aligned}
 \bbZ(B(v,u),z)
 &=\bw_{(i,p)\in J}\bigl(z(i,p)\ra B(v,u)(i,p)\bigr)\\
 &=\bbL_1\Bigl(u,\bw_{(i,p)\in J}\bigl(\ct{z(i,p)}{(p\implone^i v)}\bigr)\Bigr)\\
 &=\bbL_2\Bigl(v,\bw_{(i,p)\in J}\bigl(\ct{z(i,p)}{(p\impltwo_i u)}\bigr)\Bigr).
\end{aligned}
\]
Thus $B$ is a left adjoint in each variable and, together with the two right adjoints displayed above, forms a two-variable $\sV$-adjunction~\cite[Lemmas~3.1 and~3.2]{ShenTang2022}.

For a context $(X,Y,\phi)$, regard $X$ and $Y$ as discrete $\sV$-categories and define
\[
 \psi\colon X^\op\otimes Y\to\bbZ,\quad \psi(x,y)=\delta((|y|,\phi(x,y)),e),
\]
where $\delta$ is taken in $\sV^J$. In both $\bbL_1$ and $\bbL_2$, cotensor with $\bot_V$ gives the top element and cotensor with $e$ is the identity. Hence at $z=\psi(x,y)$ the two meets reduce to $\phi(x,y)\implone^{|y|}v$ and $\phi(x,y)\impltwo_{|y|}u$, respectively. Thus~\cite[Proposition~5.1 and Theorem~6.2]{ShenTang2022} applied to $\psi$ yield the Isbell adjunction~\eqref{rep:eq:formal-fibre-isbell} and the hom equality~\eqref{rep:eq:target-mixed}. By Proposition~\ref{prop:coordinates} below, the functors in Theorem~\ref{rep:thm:representation} are indeed $\sV$-bifunctors on $X\otimes\bbL_1$ and $Y\otimes\bbL_2^\op$, respectively.

In Example~\ref{ex:no-output-action} one may simply take $\bbZ=\sV$, $B(v,u)=v*u$ and $\psi=\phi$ via $\two=\{0,1\}\subseteq[0,1]$, since $p\implone v=v\ra p$ and $p\impltwo u=u\ra p$ for all $p\in\two$. In the general construction, each column of $\psi$ must take its values in $\{\delta((i,p),e)\mid p\in P\}$ for a single $i\in I$. This restriction is central to the representability problem in Section~\ref{sec:fixed-frame}.
\end{remark}

We now turn to multi-adjoint property-oriented frames. Recall that a \emph{multi-adjoint property-oriented frame}~\cite{Medina2012,LaiShen2021} is given by a family of adjoint triples with respect to the complete lattices $P,L_2,L_1$. Explicitly, the maps
\[
 \conj_i\colon P\times L_2\to L_1,\quad
 \implone^i\colon L_1\times L_2\to P,\quad
 \impltwo_i\colon L_1\times P\to L_2
\]
satisfy
\[
 z\conj_i y\le x
 \iff z\le x\implone^i y
 \iff y\le x\impltwo_i z
\]
for all $i\in I$, $x\in L_1$, $y\in L_2$ and $z\in P$. As before, we write $\mathcal L=(L_1,L_2,P,(\conj_i)_{i\in I})$. For each $i\in I$ and $p\in P$, we have an adjunction
\[
 p\conj_i-\dv -\impltwo_i p\colon L_1\to L_2.
\]
As in the formal case, we equip $L_1$ and $L_2$ with separated complete $\sV$-category structures $\bbL_1$ and $\bbL_2$, respectively, inducing their given orders.

\begin{definition}
\label{def:balanced-property}
A multi-adjoint property-oriented frame $\mathcal L$ is \emph{balanced over $\sV$} if
\begin{equation}
\label{par:eq:P-equiv}
 s\cdot(z\conj_i y)=z\conj_i(s\cdot y)
\end{equation}
for all $i\in I$, $s\in V$, $z\in P$ and $y\in L_2$.
\end{definition}

The following construction extends~\cite[Proposition~5.2]{LaiShen2021} by replacing the endomorphism quantale at $\infty$ with $\sV$.

\begin{proposition}
\label{prop:property-quantaloid}
Each multi-adjoint property-oriented frame $\mathcal L$ balanced over $\sV$ gives rise to a quantaloid $\CQ_{\CL,\sV}^{\mathrm P}$ with the following data.
\begin{itemize}[beginpenalty=10000]
\item Its object set is $(\CQ_{\CL,\sV}^{\mathrm P})_\ob=\{0,\infty\}\amalg I$.
\item $\CQ_{\CL,\sV}^{\mathrm P}(0,i)=P$, $\CQ_{\CL,\sV}^{\mathrm P}(i,\infty)=L_2$ and $\CQ_{\CL,\sV}^{\mathrm P}(0,\infty)=L_1$ for all $i\in I$.
\item The endomorphism quantale at $\infty$ is $\sV$, with $\id_\infty=e$, and $\CQ_{\CL,\sV}^{\mathrm P}(r,r)=\{\bot_{r,r}<\id_r\}$ for every object $r\ne\infty$. All remaining hom-sets are singletons.
\item Compositions in $\CQ_{\CL,\sV}^{\mathrm P}$ are given by
\begin{equation}
\label{eq:P-composition}
 v\circ p=p\conj_i v,\quad s\circ v=s\cdot v,\quad
 s\circ u=s\cdot u,\quad s\circ t=s*t
\end{equation}
for all $i\in I$, $p\in\CQ_{\CL,\sV}^{\mathrm P}(0,i)=P$, $v\in\CQ_{\CL,\sV}^{\mathrm P}(i,\infty)=L_2$, $u\in\CQ_{\CL,\sV}^{\mathrm P}(0,\infty)=L_1$ and $s,t\in\CQ_{\CL,\sV}^{\mathrm P}(\infty,\infty)=V$.
\item The left and right implications in $\CQ_{\CL,\sV}^{\mathrm P}$ are given by
\[
 u\qleft p=u\impltwo_i p,\quad v\qright u=u\implone^i v,\quad u'\qleft u=\bbL_1(u,u'),\quad v'\qleft v=\bbL_2(v,v')
\]
for all $i\in I$, $u,u'\in\CQ_{\CL,\sV}^{\mathrm P}(0,\infty)=L_1$, $v,v'\in\CQ_{\CL,\sV}^{\mathrm P}(i,\infty)=L_2$ and $p\in\CQ_{\CL,\sV}^{\mathrm P}(0,i)=P$. For each $s\in\CQ_{\CL,\sV}^{\mathrm P}(\infty,\infty)=V$, $s\qright-$ is given by cotensor with $s$ in both $\bbL_1$ and $\bbL_2$. Both $s\qright-$ and $-\qleft s$ coincide with $s\ra-$ on $V$.
\end{itemize}
\end{proposition}
\begin{proof}
As in the proof of Proposition~\ref{prop:special-quantaloid}, associativity reduces to
\[
 s\circ(v\circ p)=s\cdot(p\conj_i v)=p\conj_i(s\cdot v)=(s\circ v)\circ p,
\]
where the middle equality is precisely~\eqref{par:eq:P-equiv}. The implications follow from~\eqref{eq:residuation} and~\eqref{eq:module-hom}.
\end{proof}

\begin{proposition}
\label{prop:balance-property}
A multi-adjoint property-oriented frame $\mathcal L$ is balanced over $\sV$ if and only if
\[
 p\conj_i-\dv -\impltwo_i p\colon\bbL_1\to\bbL_2
\]
in $\sV\text{-}\Cat$ for all $i\in I$ and $p\in P$.
\end{proposition}
\begin{proof}
By Section~\ref{subsec:v-categories}, the underlying adjunction lifts to a $\sV$-adjunction if and only if $p\conj_i-$ preserves tensors, which is precisely~\eqref{par:eq:P-equiv}.
\end{proof}

As in the formal case, a context $(X,Y,\phi)$ of a multi-adjoint property-oriented frame $\mathcal L$ consists of a $P$-valued relation $\phi\colon X\times Y\to P$ together with a type map $|-|\colon Y\to I$. Suppose that $\mathcal L$ is balanced over $\sV$. Putting $|x|=0$ for all $x\in X$, we may regard $\phi\colon X\qrel Y$ as a $\CQ_{\CL,\sV}^{\mathrm P}$-distributor between the discrete $\CQ_{\CL,\sV}^{\mathrm P}$-categories $X$ and $Y$ (cf.~\cite[Proposition~5.3]{LaiShen2021}). By Proposition~\ref{prop:property-quantaloid}, we have, in $\sV\text{-}\Cat$,
\[
 (\CP Y)_\infty=\bbL_2^Y\quad\text{and}\quad(\CP X)_\infty=\bbL_1^X.
\]
Restricting the Kan adjunction~\eqref{eq:kan-adjunction} induced by $\phi$ to the $\infty$-fibres gives the $\sV$-adjunction
\[
\begin{tikzcd}[column sep=2.65em]
 \bbL_2^Y \arrow[r,shift left=.8ex,"{\phi^*}"] \arrow[r,phantom,"{\scriptstyle\bot}"{anchor=center,inner sep=0pt}] & \bbL_1^X \arrow[l,shift left=.8ex,"{\phi_*}"]
\end{tikzcd}
\]
given by
\begin{equation}
\label{par:eq:P-TR}
 (\phi^*g)(x)=\bv_{y\in Y}\big(\phi(x,y)\conj_{|y|}g(y)\big)\quad\text{and}\quad (\phi_*f)(y)=\bw_{x\in X}\big(f(x)\impltwo_{|y|}\phi(x,y)\big)
\end{equation}
for all $g\in L_2^Y$, $f\in L_1^X$, $x\in X$ and $y\in Y$.

As in Remark~\ref{rem:multi-adjoint-concepts}, the multi-adjoint property-oriented concepts of $(X,Y,\phi)$ are the pairs $(g,f)\in L_2^Y\times L_1^X$ with $\phi^*g=f$ and $\phi_*f=g$. For all $g,h\in(\CK_\phi)_\infty$, we have
\[
 \bbL_2^Y(g,h)=\bbL_2^Y(g,\phi_*\phi^*h)=\bbL_1^X(\phi^*g,\phi^*h).
\]
Thus the assignment $g\mapsto(g,\phi^*g)$ identifies $(\CK_\phi)_\infty$ with the $\sV$-category of multi-adjoint property-oriented concepts.

\begin{theorem}
\label{par:thm:P}
Let $(X,Y,\phi)$ be a context of a balanced property-oriented frame $\mathcal L$ over $\sV$. A separated complete $\sV$-category $\bbA$ is isomorphic to $(\CK_\phi)_\infty$ if and only if there exist a sup-dense $\sV$-functor $F\colon Y\times L_2\to\bbA$ and an inf-dense $\sV$-functor $G\colon X\times L_1\to\bbA$ such that
\begin{equation}
\label{par:eq:P-mixed}
 \bbA(F(y,v),G(x,u))=\bbL_1(\phi(x,y)\conj_{|y|}v,u)=\bbL_2(v,u\impltwo_{|y|}\phi(x,y))
\end{equation}
for all $x\in X$, $y\in Y$, $u\in L_1$ and $v\in L_2$.
\end{theorem}
\begin{proof}
By Proposition~\ref{prop:property-quantaloid}, we have
\[
 Y_\infty^\sharp=Y\times L_2\quad\text{and}\quad X_\infty^\sharp=X\times L_1
\]
as discrete $\sV$-categories. Moreover, by Propositions~\ref{prop:property-quantaloid} and~\ref{prop:balance-property},
\[
 u\qleft(v\circ\phi(x,y))=\bbL_1(\phi(x,y)\conj_{|y|}v,u)=\bbL_2(v,u\impltwo_{|y|}\phi(x,y)).
\]
The conclusion now follows from Theorem~\ref{thm:fibre-kan} with $q=\infty$.
\end{proof}

Finally, we consider multi-adjoint object-oriented frames. Recall that a \emph{multi-adjoint object-oriented frame}~\cite{Medina2012,LaiShen2021} is given by a family of adjoint triples with respect to the complete lattices $L_1,P,L_2$. Explicitly, the maps
\[
 \conj_i\colon L_1\times P\to L_2,\quad
 \implone^i\colon L_2\times P\to L_1,\quad
 \impltwo_i\colon L_2\times L_1\to P
\]
satisfy
\[
 x\conj_i z\le y
 \iff x\le y\implone^i z
 \iff z\le y\impltwo_i x
\]
for all $i\in I$, $x\in L_1$, $y\in L_2$ and $z\in P$. As before, we write $\mathcal L=(L_1,L_2,P,(\conj_i)_{i\in I})$. For each $i\in I$ and $p\in P$, we have an adjunction
\[
 -\conj_i p\dv -\implone^i p\colon L_2\to L_1.
\]
We retain the separated complete $\sV$-category structures $\bbL_1$ and $\bbL_2$ on $L_1$ and $L_2$, respectively.

\begin{definition}
\label{def:balanced-object}
A multi-adjoint object-oriented frame $\mathcal L$ is \emph{balanced over $\sV$} if
\begin{equation}
\label{par:eq:O-equiv}
 (s\cdot x)\conj_i z=s\cdot(x\conj_i z)
\end{equation}
for all $i\in I$, $s\in V$, $x\in L_1$ and $z\in P$.
\end{definition}

The following construction extends~\cite[Proposition~5.5]{LaiShen2021} by replacing the endomorphism quantale at $-1$ with $\sV$.

\begin{proposition}
\label{prop:object-quantaloid}
Each multi-adjoint object-oriented frame $\mathcal L$ balanced over $\sV$ gives rise to a quantaloid $\CQ_{\CL,\sV}^{\mathrm O}$ with the following data.
\begin{itemize}[beginpenalty=10000]
\item Its object set is $(\CQ_{\CL,\sV}^{\mathrm O})_\ob=\{-1,0\}\amalg I$.
\item $\CQ_{\CL,\sV}^{\mathrm O}(-1,0)=L_1$, $\CQ_{\CL,\sV}^{\mathrm O}(0,i)=P$ and $\CQ_{\CL,\sV}^{\mathrm O}(-1,i)=L_2$ for all $i\in I$.
\item The endomorphism quantale at $-1$ is $\sV$, with $\id_{-1}=e$, and $\CQ_{\CL,\sV}^{\mathrm O}(r,r)=\{\bot_{r,r}<\id_r\}$ for every object $r\ne -1$. All remaining hom-sets are singletons.
\item Compositions in $\CQ_{\CL,\sV}^{\mathrm O}$ are given by
\begin{equation}
\label{eq:O-composition}
 p\circ u=u\conj_i p,\quad u\circ s=s\cdot u,\quad
 v\circ s=s\cdot v,\quad s\circ t=s*t
\end{equation}
for all $i\in I$, $u\in\CQ_{\CL,\sV}^{\mathrm O}(-1,0)=L_1$, $p\in\CQ_{\CL,\sV}^{\mathrm O}(0,i)=P$, $v\in\CQ_{\CL,\sV}^{\mathrm O}(-1,i)=L_2$ and $s,t\in\CQ_{\CL,\sV}^{\mathrm O}(-1,-1)=V$.
\item The left and right implications in $\CQ_{\CL,\sV}^{\mathrm O}$ are given by
\[
 v\qleft u=v\impltwo_i u,\quad p\qright v=v\implone^i p,\quad u\qright u'=\bbL_1(u,u'),\quad v\qright v'=\bbL_2(v,v')
\]
for all $i\in I$, $u,u'\in\CQ_{\CL,\sV}^{\mathrm O}(-1,0)=L_1$, $v,v'\in\CQ_{\CL,\sV}^{\mathrm O}(-1,i)=L_2$ and $p\in\CQ_{\CL,\sV}^{\mathrm O}(0,i)=P$. For each $s\in\CQ_{\CL,\sV}^{\mathrm O}(-1,-1)=V$, $-\qleft s$ is given by cotensor with $s$ in both $\bbL_1$ and $\bbL_2$. Both $s\qright-$ and $-\qleft s$ coincide with $s\ra-$ on $V$.
\end{itemize}
\end{proposition}
\begin{proof}
As in Proposition~\ref{prop:property-quantaloid}, associativity reduces to
\[
 p\circ(u\circ s)=(s\cdot u)\conj_i p=s\cdot(u\conj_i p)=(p\circ u)\circ s,
\]
which follows from~\eqref{par:eq:O-equiv}. The implications follow by residuation.
\end{proof}

\begin{proposition}
\label{prop:balance-object}
A multi-adjoint object-oriented frame $\mathcal L$ is balanced over $\sV$ if and only if
\[
 -\conj_i p\dv -\implone^i p\colon\bbL_2\to\bbL_1
\]
in $\sV\text{-}\Cat$ for all $i\in I$ and $p\in P$.
\end{proposition}
\begin{proof}
As in Proposition~\ref{prop:balance-property}, \eqref{par:eq:O-equiv} amounts to preservation of tensors by $-\conj_i p$ for all $i\in I$ and $p\in P$.
\end{proof}

A context $(X,Y,\phi)$ of a multi-adjoint object-oriented frame $\mathcal L$ is defined in the same way as in the property-oriented case. Suppose that $\mathcal L$ is balanced over $\sV$. Putting $|x|=0$ for all $x\in X$, we may regard $\phi\colon X\qrel Y$ as a $\CQ_{\CL,\sV}^{\mathrm O}$-distributor between the discrete $\CQ_{\CL,\sV}^{\mathrm O}$-categories $X$ and $Y$ (cf.~\cite[Proposition~5.6]{LaiShen2021}). By Proposition~\ref{prop:object-quantaloid}, we have, in $\sV\text{-}\Cat$,
\[
 (\CPd Y)_{-1}=(\bbL_2^\op)^Y\quad\text{and}\quad(\CPd X)_{-1}=(\bbL_1^\op)^X.
\]
Restricting the dual Kan adjunction~\eqref{eq:dual-kan-adjunction} induced by $\phi$ to the $(-1)$-fibres gives the $\sV$-adjunction
\[
\begin{tikzcd}[column sep=2.65em]
 (\bbL_2^\op)^Y \arrow[r,shift left=.8ex,"{\phi_\dagger}"] \arrow[r,phantom,"{\scriptstyle\bot}"{anchor=center,inner sep=0pt}] & (\bbL_1^\op)^X \arrow[l,shift left=.8ex,"{\phi^\dagger}"]
\end{tikzcd}
\]
given by
\begin{equation}
\label{par:eq:O-TR}
 (\phi_\dagger g)(x)=\bw_{y\in Y}\big(g(y)\implone^{|y|}\phi(x,y)\big)\quad\text{and}\quad (\phi^\dagger f)(y)=\bv_{x\in X}\big(f(x)\conj_{|y|}\phi(x,y)\big)
\end{equation}
for all $g\in L_2^Y$, $f\in L_1^X$, $x\in X$ and $y\in Y$, where the meet and the join are taken in $L_1$ and $L_2$, respectively.

The multi-adjoint object-oriented concepts of $(X,Y,\phi)$ are the pairs $(g,f)\in L_2^Y\times L_1^X$ with $\phi_\dagger g=f$ and $\phi^\dagger f=g$. By the adjunction $\phi_\dagger\dv\phi^\dagger$, we have
\[
 (\CK^\dagger_\phi)_{-1}(g,h)=\bbL_2^Y(h,g)=\bbL_1^X(\phi_\dagger h,\phi_\dagger g)
\]
for all $g,h\in(\CK^\dagger_\phi)_{-1}$. In particular, the underlying order of $(\CK^\dagger_\phi)_{-1}$ is the reverse pointwise order on the extents.

\begin{theorem}
\label{par:thm:O}
Let $(X,Y,\phi)$ be a context of a balanced object-oriented frame $\mathcal L$ over $\sV$. A separated complete $\sV$-category $\bbA$ is isomorphic to $(\CK^\dagger_\phi)_{-1}$ if and only if there exist a sup-dense $\sV$-functor $F\colon Y\times L_2\to\bbA$ and an inf-dense $\sV$-functor $G\colon X\times L_1\to\bbA$ such that
\begin{equation}
\label{par:eq:O-mixed}
 \bbA(F(y,v),G(x,u))=\bbL_2(u\conj_{|y|}\phi(x,y),v)=\bbL_1(u,v\implone^{|y|}\phi(x,y))
\end{equation}
for all $x\in X$, $y\in Y$, $u\in L_1$ and $v\in L_2$.
\end{theorem}
\begin{proof}
Apply Theorem~\ref{thm:fibre-dual-kan} with $q=-1$. By Propositions~\ref{prop:object-quantaloid} and~\ref{prop:balance-object}, we have
\[
 Y_{-1}^\flat=Y\times L_2\quad\text{and}\quad X_{-1}^\flat=X\times L_1
\]
as discrete $\sV$-categories, with
\[
 (\phi(x,y)\circ u)\qright v=\bbL_2(u\conj_{|y|}\phi(x,y),v)=\bbL_1(u,v\implone^{|y|}\phi(x,y)).\qedhere
\]
\end{proof}

Theorems~\ref{rep:thm:representation}, \ref{par:thm:P} and~\ref{par:thm:O} give an affirmative answer to the first question raised in~\cite[Section~6]{LaiShen2021} and extend the corresponding representation theorems to separated complete $\sV$-categories.

\begin{example}
\label{ex:classical-representations}
Let $\sV=\two$ and $I=\{1,\ldots,n\}$. All three kinds of frames are balanced, since $0$ acts by the bottom map and $1$ by the identity. For each of the three fibres in~\cite[Theorems~4.2, 5.4 and~5.7]{LaiShen2021}, let $A$ be the underlying complete lattice of $\bbA$ in the corresponding representation theorem. By Corollaries~\ref{cor:fibre-density}, \ref{cor:fibre-density-P} and~\ref{cor:fibre-density-O}, we may take $F$ to be $\vee$-dense and $G$ to be $\wedge$-dense in $A$. In $A^\op$, $F$ is therefore $\wedge$-dense and $G$ is $\vee$-dense. Ordering concepts by inclusion of extents gives the following comparisons.
\begin{enumerate}[label=(\arabic*)]
\item \emph{Formal case.}\label{ex:classical-formal} By Remark~\ref{rem:multi-adjoint-concepts} and~\cite[Definition~8]{Medina2009}, we pass to $A^\op$ in Theorem~\ref{rep:thm:representation} to obtain
\[
 G(y,v)\le_{A^\op}F(x,u)\iff u\conj_{|y|}v\le\phi(x,y).
\]
For nonempty $X,Y$ and a complete lattice $P$, this recovers the classical representation theorem~\cite[Definition~16 and Theorem~20]{Medina2009}.
\item \emph{Property-oriented case.}\label{ex:classical-property} The order in Theorem~\ref{par:thm:P} agrees with that in~\cite[Section~4]{Medina2012}, and~\eqref{par:eq:P-mixed} becomes
\[
 F(y,v)\le_A G(x,u)\iff\phi(x,y)\conj_{|y|}v\le u.
\]
\item \emph{Object-oriented case.}\label{ex:classical-object} Passing to $A^\op$ in Theorem~\ref{par:thm:O} gives the order in~\cite[Section~5]{Medina2012}, and~\eqref{par:eq:O-mixed} becomes
\[
 G(x,u)\le_{A^\op}F(y,v)\iff u\conj_{|y|}\phi(x,y)\le v.
\]
\end{enumerate}
\end{example}

\section{Representability over a fixed frame}
\label{sec:fixed-frame}

We now fix a balanced multi-adjoint frame over $\sV$ and ask which separated complete $\sV$-categories it represents as the context varies. Throughout this section, we write $A$ for the underlying complete lattice of a separated complete $\sV$-category $\bbA$. For each of the three kinds of frames, we give a criterion in terms of a pair of $\sV$-adjunctions. When $\sV=\two$, we use these criteria to determine which frames represent every complete lattice. In the formal case, we first show that $F(x,-)$ and $G(y,-)$ in Theorem~\ref{rep:thm:representation} are a left and a right adjoint, respectively.

\begin{proposition}
\label{prop:coordinates}
Let $(X,Y,\phi)$ be a context of a balanced formal frame $\mathcal L$ over $\sV$ and $\bbA$ a separated complete $\sV$-category. For any $\sV$-functors
\[
 F\colon X\times L_1\to\bbA\quad\text{and}\quad G\colon Y\times L_2\to\bbA
\]
satisfying~\eqref{rep:eq:target-mixed}, the following conditions are equivalent.
\begin{enumerate}[label=(\arabic*)]
\item $F$ is $\vee$-dense and $G$ is $\wedge$-dense.
\item $F\colon X\otimes\bbL_1\to\bbA$ is a sup-dense $\sV$-bifunctor and $G\colon Y\otimes\bbL_2^\op\to\bbA$ is an inf-dense $\sV$-bifunctor.
\end{enumerate}
In this case, there exists a $\sV$-isomorphism $H\colon\bbA\to(\CM_\phi)_0$ such that
\[
 F(x,-)\dv\operatorname{ev}_x H\colon\bbA\to\bbL_1\quad\text{and}\quad \operatorname{ev}_y\phi_\uparrow H\dv G(y,-)\colon\bbL_2^\op\to\bbA
\]
for all $x\in X$ and $y\in Y$.
\end{proposition}
\begin{proof}
By~\eqref{rep:eq:interchange} and Corollary~\ref{cor:fibre-density}, \textup{(1)} is equivalent to sup-density of $F$ and inf-density of $G$ on the discrete domains. Since both properties depend only on the images of the functors, \textup{(2)} implies \textup{(1)}. Suppose that \textup{(1)} holds. Let $H\colon\bbA\to(\CM_\phi)_0$ be the $\sV$-isomorphism constructed in the proof of Theorem~\ref{thm:fibre-isbell}. Since $X$ and $Y$ are discrete, \eqref{eq:isbell-fibre-iso} gives
\begin{equation}
\label{rep:eq:canonical-generators}
 HF(x,-)=\phi^\downarrow\phi_\uparrow\delta(x,-)\quad\text{and}\quad HG(y,-)=\phi^\downarrow\epsilon(y,-).
\end{equation}
With codomains restricted to $(\CM_\phi)_0$, $\phi^\downarrow\phi_\uparrow$ is left adjoint to the inclusion and $\phi^\downarrow$ is right adjoint to the restriction of $\phi_\uparrow$. Composing these adjunctions with the evaluation adjunctions in~\eqref{eq:power-evaluation} and transporting them along $H$ yields the desired $\sV$-adjunctions. Hence $F$ and $G$ are $\sV$-bifunctors since $X$ and $Y$ are discrete. Their images remain unchanged, so \textup{(2)} follows.
\end{proof}

Passing to the underlying orders in Proposition~\ref{prop:coordinates}, we obtain
\begin{equation}
\label{rep:eq:automatic-adjoints}
 (Ha)(x)=\bv\{u\mid F(x,u)\le a\}\quad\text{and}\quad (\phi_\uparrow Ha)(y)=\bv\{v\mid a\le G(y,v)\}
\end{equation}
for all $a\in\bbA_\ob$, $x\in X$ and $y\in Y$. By~\eqref{ff:eq:power-components}, the two families of adjunctions in Proposition~\ref{prop:coordinates} give $U\dv H$ and $K\dv D$, with $H$ viewed as a functor into $\bbL_1^X$. Following~\cite[Theorem~3.3 and Corollary~3.4]{LaiShen2017}, we determine when $HD=\phi^\downarrow$ for some context $\phi$ of $\mathcal L$.

\begin{theorem}
\label{ff:thm:criterion}
\begin{samepage}
Let $\mathcal L$ be a balanced formal frame over $\sV$ and $\bbA$ a separated complete $\sV$-category. The following conditions are equivalent.
\begin{enumerate}[label=(\arabic*)]
\item $\bbA\cong(\CM_\phi)_0$ for some context $(X,Y,\phi)$ of $\mathcal L$.
\item There exist sets $X,Y$, a type map $|-|\colon Y\to I$ and $\sV$-adjunctions
\[
 U\dv H\colon\bbA\to\bbL_1^X\quad\text{and}\quad K\dv D\colon(\bbL_2^\op)^Y\to\bbA
\]
such that
\begin{equation}
\label{ff:eq:power-surjections}
 UH=DK=\id_{\bbA}
\end{equation}
and
\begin{equation}
\label{ff:eq:compatibility}
 \operatorname{ev}_xHD\epsilon(y,-)\in\{p\implone^{|y|}-\mid p\in P\}
\end{equation}
for all $x\in X$ and $y\in Y$.
\end{enumerate}
\end{samepage}
\end{theorem}
\begin{proof}
$(1)\Rightarrow(2)$. Identify $\bbA$ with $(\CM_\phi)_0$ and let $H$ be the inclusion into $\bbL_1^X$. Put
\[
 Uf=\phi^\downarrow\phi_\uparrow f,\quad Ka=\phi_\uparrow Ha,\quad Dg=\phi^\downarrow g.
\]
Restricting the Isbell adjunction gives $U\dv H$ and $K\dv D$ with $UH=DK=\id_{\bbA}$. Since $\epsilon(y,v)$ takes the value $\bot_{L_2}$ away from $y$ and $p\implone^i\bot_{L_2}=\top_{L_1}$, \eqref{rep:eq:formal-fibre-isbell} gives
\[
 \operatorname{ev}_xHD\epsilon(y,-)=\phi(x,y)\implone^{|y|}-.
\]

$(2)\Rightarrow(1)$. For each $x\in X$ and $y\in Y$, put
\[
 \phi(x,y)=\bw\{p\in P\mid\operatorname{ev}_xHD\epsilon(y,-)=p\implone^{|y|}-\}.
\]
The set is nonempty by~\eqref{ff:eq:compatibility} and contains its meet since $-\implone^{|y|}v$ preserves arbitrary meets for every $v\in L_2$. As a right adjoint, $HD$ preserves arbitrary meets. Hence~\eqref{eq:power-evaluation} and~\eqref{rep:eq:formal-fibre-isbell} give
\[
 (HDg)(x)=\bw_{y\in Y}\operatorname{ev}_xHD\epsilon(y,g(y))=\bw_{y\in Y}\bigl(\phi(x,y)\implone^{|y|}g(y)\bigr)=(\phi^\downarrow g)(x)
\]
for all $g\in(L_2^\op)^Y$ and $x\in X$. Thus $HD=\phi^\downarrow$. Since $KU\dv HD$, uniqueness of left adjoints gives $KU=\phi_\uparrow$. By~\eqref{ff:eq:power-surjections},
\[
 \phi^\downarrow\phi_\uparrow=HDKU=HU.
\]
Since $UH=\id_{\bbA}$, $H$ restricts to a $\sV$-isomorphism $\bbA\cong(\CM_\phi)_0$ with inverse $U|_{(\CM_\phi)_0}$.
\end{proof}

By~\eqref{ff:eq:power-components}, the $\sV$-adjunctions in Theorem~\ref{ff:thm:criterion}\textup{(2)} have the following components for $x\in X$ and $y\in Y$.
\[
 F(x,-)=U\delta(x,-)\dv\operatorname{ev}_xH=R(x,-)\colon\bbA\to\bbL_1,
\]
\[
 L(y,-)=\operatorname{ev}_yK\dv D\epsilon(y,-)=G(y,-)\colon\bbL_2^\op\to\bbA.
\]
If $HD=\phi^\downarrow$, then $D\phi_\uparrow=DKU=U$. Thus for all $a\in\bbA_\ob$ and $f\in(\CM_\phi)_0$,
\begin{equation}
\label{ff:eq:explicit-isomorphism}
 Ha=(R(x,a))_{x\in X},\quad H^{-1}f=\bv_{x\in X}F(x,f(x))=\bw_{y\in Y}G(y,(\phi_\uparrow f)(y)).
\end{equation}
By Section~\ref{subsec:v-categories}, \eqref{ff:eq:power-surjections} holds precisely when $F$ is sup-dense and $G$ is inf-dense or, equivalently, when $F$ is $\vee$-dense and $G$ is $\wedge$-dense. In coordinates, for all $a\in\bbA_\ob$,
\begin{equation}
\label{ff:eq:density}
 a=\bv_{x\in X}F(x,R(x,a))=\bw_{y\in Y}G(y,L(y,a)).
\end{equation}

For each $y\in Y$, put $i=|y|$. Condition~\eqref{ff:eq:compatibility} means that for every $x\in X$ there exists $p\in P$ such that
\begin{equation}
\label{ff:eq:formal-composite}
 R(x,-)G(y,-)=p\implone^i-\quad\text{and}\quad L(y,-)F(x,-)=p\impltwo_i-.
\end{equation}
These equalities are equivalent by Proposition~\ref{prop:balance-formal} and uniqueness of adjoints. The type $i$ depends only on $y$, whereas $p$ may depend on both $x$ and $y$. By adjunction, \eqref{ff:eq:formal-composite} is equivalent to
\begin{equation}
\label{ff:eq:order-incidence}
 F(x,u)\le G(y,v)\iff u\conj_i v\le p
\end{equation}
for all $u\in L_1$ and $v\in L_2$. Moreover, $F(x,-)\dv R(x,-)$ and~\eqref{rep:eq:interchange} give
\[
 \bbA(F(x,u),G(y,v))=\bbL_1(u,p\implone^i v)=\bbL_2(v,p\impltwo_i u),
\]
which is precisely~\eqref{rep:eq:target-mixed} with $\phi(x,y)=p$. Thus~\eqref{ff:eq:power-surjections} and~\eqref{ff:eq:compatibility} give the component form of the density and compatibility conditions in Theorem~\ref{rep:thm:representation}. For $\sV=\two$, passing to $A^\op$ as in Example~\ref{ex:classical-representations}\ref{ex:classical-formal}, we recover from~\eqref{rep:eq:automatic-adjoints}, \eqref{ff:eq:explicit-isomorphism} and~\eqref{ff:eq:formal-composite} the residuation formulas, the isomorphism and the incidence criterion of~\cite[Propositions~6, 3 and~7]{MedinaOjeda2009}, respectively.

\begin{example}
\label{ff:ex:same-carriers}
Condition~\eqref{ff:eq:compatibility} in Theorem~\ref{ff:thm:criterion} is essential. Take $V=P=A=\two$, $L_1=L_2=\two^2$ and $u\conj v=(u_1\wedge v_1)\vee(u_2\wedge v_2)$. For singleton sets $X,Y$, \eqref{ff:eq:power-surjections} holds with the surjective left adjoint $U\colon L_1\to A$, $u\mapsto u_1$, and the surjective right adjoint $D\colon L_2^\op\to A$, $v\mapsto\neg v_1$. In any context representing $\two$, each $\phi(x,y)\implone-$ would factor through $\two$ by~\eqref{ff:eq:formal-composite}. Since $0\implone v=(\neg v_1,\neg v_2)$ takes four values, $\phi$ would be constantly $1$, giving only one fixed point.
\end{example}

A $\CQ$-distributor is uniquely determined by any of the three adjunctions it induces~\cite[Theorems~5.1.3 and~6.2.7]{Shen2014}. This uniqueness may be lost upon restriction to a fibre. Indeed, for a fixed $i\in I$, distinct $p\in P$ may yield the same map $p\implone^i-$, for instance when $\conj_i$ is constantly $\bot_P$. The following proposition expresses the meet in the proof of Theorem~\ref{ff:thm:criterion} as a join of products.

\begin{proposition}
\label{ff:prop:extremal-context}
Let $(X,Y,\phi)$ be a context of a balanced formal frame $\mathcal L$ over $\sV$. For the given type map $|-|\colon Y\to I$, the least $P$-valued relation on $X\times Y$ inducing the same restricted Isbell adjunction as $\phi$ is given by
\[
 \widehat\phi(x,y)=\bv_{v\in L_2}(\phi(x,y)\implone^i v)\conj_i v=\bv_{u\conj_i v\le\phi(x,y)}u\conj_i v
\]
for all $x\in X$ and $y\in Y$, where $i=|y|$.
\end{proposition}
\begin{proof}
For any $\psi\colon X\times Y\to P$, \eqref{rep:eq:formal-fibre-isbell} gives $(\psi^\downarrow\epsilon(y,v))(x)=\psi(x,y)\implone^{|y|}v$. Since $\phi^\downarrow$ and $\psi^\downarrow$ preserve meets, they coincide if and only if they agree on all $\epsilon(y,v)$ by~\eqref{eq:power-evaluation}. By uniqueness of left adjoints and residuation, $\psi$ therefore induces the same adjunction as $\phi$ if and only if
\[
 u\conj_i v\le\psi(x,y)\iff u\conj_i v\le\phi(x,y)
\]
for all $x\in X$, $y\in Y$, $u\in L_1$ and $v\in L_2$, where $i=|y|$. The join of all products below $\phi(x,y)$ satisfies this equivalence and lies below every such $\psi(x,y)$. For fixed $v$, the greatest admissible $u$ is $\phi(x,y)\implone^i v$, giving the first expression.
\end{proof}

The restricted Isbell adjunction uniquely determines the relation for every choice of $X,Y$ and $|-|\colon Y\to I$ if and only if $\conj_i\colon L_1\times L_2\to P$ is $\vee$-dense for every $i\in I$. Indeed, $\vee$-density gives $\widehat\phi=\phi$. Conversely, applying this equality to singleton contexts of type $i$ with arbitrary value $p\in P$ gives $p=\bv_{u\conj_i v\le p}u\conj_i v$. By Proposition~\ref{ff:prop:extremal-context} and~\eqref{ff:eq:formal-composite}--\eqref{ff:eq:order-incidence}, the least relation with $HD=\phi^\downarrow$ in Theorem~\ref{ff:thm:criterion}\textup{(2)} is given by
\begin{equation}
\label{ff:eq:canonical-context}
 \widehat\phi(x,y)=\bv_{v\in L_2}R(x,G(y,v))\conj_{|y|}v=\bv_{F(x,u)\le G(y,v)}u\conj_{|y|}v.
\end{equation}

Fixing only the induced closure operator need not yield a least relation. Let $V=L_1=L_2=P=\two$, $\conj=\wedge$ and $X=Y=\{1,2\}$. The diagonal and its complement both induce the identity closure on $\two^X$. Their only common lower bound is the empty relation, whose closed sets are $\varnothing$ and $X$.

Enlarging either family of component adjunctions preserves the corresponding equality in~\eqref{ff:eq:density}. The next example shows how adding one left adjoint can rule out every compatible $\wedge$-dense family of right adjoints.

\begin{example}
\label{ff:ex:nonmaximal-polar}
Take $V=P=A=\two$, $L_1=L_2=\two^2$, $I=\{1,2\}$ and $u\conj_i v=u_i\wedge v_i$. For each $i\in I$, the context with $X=\{x_i\}$, $Y=\{y\}$, $|y|=i$ and $\phi(x_i,y)=0$ represents $\two$, since $F(x_i,u)=u_i$ and $G(y,v)=\neg v_i$ satisfy~\eqref{ff:eq:density} and~\eqref{ff:eq:order-incidence}. Now take $X=\{x_1,x_2\}$ with both projections. For any $y\in Y$, put $i=|y|$ and choose $j\in I$ with $j\ne i$. Taking $u_i=0$ and $u_j=1$ gives $u\conj_i v=0\le\phi(x_j,y)$ for every $v\in L_2$. Thus~\eqref{ff:eq:order-incidence} forces $G(y,v)\ge F(x_j,u)=1$, contradicting~\eqref{ff:eq:density} at $0$.
\end{example}

\begin{remark*}
Suppose that $A$ is finite. Let $a$ range over the join-irreducible elements of $A$ distinct from $\bot_A$ and $b$ over the meet-irreducible elements distinct from $\top_A$. A map into $A$ is $\vee$-dense (resp.\ $\wedge$-dense) if and only if its image contains every such $a$ (resp.\ $b$). Indeed, these join-irreducible elements generate $A$ under joins, and any join equal to $a$ has $a$ as a term. The argument for meets is dual.
\begin{enumerate}[label=(\arabic*)]
\item Every context $(X,Y,\phi)$ representing $\bbA$ can be reduced to at most one row per $a$ and one column per $b$. By~\eqref{ff:eq:density} and irreducibility, we can choose $x_a\in X$ for each $a$ and $y_b\in Y$ for each $b$ such that
\[
 a=\bv_{x\in X}F(x,R(x,a))=F(x_a,R(x_a,a))\quad\text{and}\quad b=\bw_{y\in Y}G(y,L(y,b))=G(y_b,L(y_b,b)).
\]
Restricting to these rows and columns preserves~\eqref{ff:eq:density} and~\eqref{ff:eq:order-incidence}, so the restricted context still represents $\bbA$ by Theorem~\ref{ff:thm:criterion}. For the use of irreducible elements in reducing multi-adjoint concept lattices, see~\cite{CornejoMedinaRamirez2015,CornejoMedinaRamirez2018}.
\item $\bbA$ is representable over $\mathcal L$ if and only if there are two families of $\sV$-adjunctions
\[
 F(a,-)\dv R(a,-)\colon\bbA\to\bbL_1\quad\text{and}\quad L(b,-)\dv G(b,-)\colon\bbL_2^\op\to\bbA
\]
with $a\in\im F(a,-)$ for each $a$ and $b\in\im G(b,-)$ for each $b$, such that for every $b$ there exists $i_b\in I$ satisfying
\[
 R(a,-)G(b,-)\in\{p\implone^{i_b}-\mid p\in P\}\quad\text{for all }a.
\]
For necessity, take the components at $x_a$ and $y_b$ in \textup{(1)}, allowing repetitions, and apply~\eqref{ff:eq:formal-composite}. Conversely, take $X$ and $Y$ to be the sets of all such $a$ and $b$, respectively, with $|b|=i_b$. The image conditions yield~\eqref{ff:eq:density} and the displayed condition is equivalent to~\eqref{ff:eq:formal-composite}. If $L_1,L_2,P$ and $I$ are also finite, this gives a finite test for representability.
\end{enumerate}
\end{remark*}

We now fix the set $X$ of attributes and consider the case in which $H$ in Theorem~\ref{ff:thm:criterion} is the inclusion into $\bbL_1^X$.

\begin{corollary}
\label{ff:cor:meet-generators}
Let $\mathcal L$ be a balanced formal frame over $\sV$ and $X$ a set. A full $\sV$-subcategory $\bbB$ of $\bbL_1^X$ equals $(\CM_\phi)_0$ for some context $(X,Y,\phi)$ of $\mathcal L$ if and only if, for some $C\subseteq I\times P^X$, $\bbB_\ob$ is generated under arbitrary meets in $L_1^X$ by
\[
 \{(p(x)\implone^i v)_{x\in X}\mid (i,p)\in C,\ v\in L_2\}.
\]
\end{corollary}
\begin{proof}
For any context $(X,Y,\phi)$, the image $(\CM_\phi)_0$ of the right adjoint $\phi^\downarrow$ is closed under arbitrary meets and cotensors in $\bbL_1^X$. By~\eqref{eq:power-evaluation} and~\eqref{rep:eq:formal-fibre-isbell},
\begin{equation}
\label{ff:eq:block-image}
 \phi^\downarrow g=\bw_{y\in Y}\phi^\downarrow\epsilon(y,g(y))\quad\text{and}\quad \phi^\downarrow\epsilon(y,v)=(\phi(x,y)\implone^{|y|}v)_{x\in X}.
\end{equation}
Thus $C=\{(|y|,\phi(-,y))\mid y\in Y\}$ gives the required generators. Conversely, take $Y=C$ with $|(i,p)|=i$ and $\phi(x,(i,p))=p(x)$. By~\eqref{ff:eq:block-image}, $(\CM_\phi)_0$ and $\bbB$ have the same generators and hence coincide.
\end{proof}

For a general balanced formal frame, closure under arbitrary meets and cotensors need not suffice. Indeed, for the frame of Example~\ref{ff:ex:same-carriers} and a singleton $X$, the full subcategory of $\bbL_1^X\cong\two^2$ on $\{(0,0),(1,1)\}$ is closed under both. It is isomorphic to $\two$, so this frame cannot represent it.

We now establish the corresponding results for multi-adjoint property-oriented frames.

\begin{proposition}
\label{prop:coordinates-P}
\begin{samepage}
Let $(X,Y,\phi)$ be a context of a balanced property-oriented frame $\mathcal L$ over $\sV$ and $\bbA$ a separated complete $\sV$-category. For any $\sV$-functors
\[
 F\colon Y\times L_2\to\bbA\quad\text{and}\quad G\colon X\times L_1\to\bbA
\]
satisfying~\eqref{par:eq:P-mixed}, the following conditions are equivalent.
\begin{enumerate}[label=(\arabic*)]
\item $F$ is $\vee$-dense and $G$ is $\wedge$-dense.
\item $F\colon Y\otimes\bbL_2\to\bbA$ is a sup-dense $\sV$-bifunctor and $G\colon X\otimes\bbL_1\to\bbA$ is an inf-dense $\sV$-bifunctor.
\end{enumerate}
In this case, there exists a $\sV$-isomorphism $H\colon\bbA\to(\CK_\phi)_\infty$ such that
\[
 F(y,-)\dv\operatorname{ev}_y H\colon\bbA\to\bbL_2\quad\text{and}\quad \operatorname{ev}_x\phi^* H\dv G(x,-)\colon\bbL_1\to\bbA
\]
for all $y\in Y$ and $x\in X$.
\end{samepage}
\end{proposition}
\begin{proof}
By Corollary~\ref{cor:fibre-density-P} with $q=\infty$, \textup{(1)} is equivalent to sup-density of $F$ and inf-density of $G$ on the discrete domains. Since both properties depend only on the images of the functors, \textup{(2)} implies \textup{(1)}. Suppose that \textup{(1)} holds. Since $U_Y(y,-)=\delta(y,-)$ and $N_X(x,-)=\epsilon(x,-)$, the isomorphism $H$ in~\eqref{eq:kan-fibre-iso} satisfies
\[
 HF(y,-)=\phi_*\phi^*\delta(y,-)\quad\text{and}\quad HG(x,-)=\phi_*\epsilon(x,-).
\]
The desired adjunctions and \textup{(2)} follow as in the proof of Proposition~\ref{prop:coordinates}, using $\phi^*\dv\phi_*$ and~\eqref{eq:power-evaluation}.
\end{proof}

Passing to the underlying orders in Proposition~\ref{prop:coordinates-P}, we obtain
\[
 (Ha)(y)=\bv\{v\mid F(y,v)\le a\}\quad\text{and}\quad (\phi^*Ha)(x)=\bw\{u\mid a\le G(x,u)\}
\]
for all $a\in\bbA_\ob$, $y\in Y$ and $x\in X$. By~\eqref{ff:eq:power-components}, the two families of adjunctions in Proposition~\ref{prop:coordinates-P} give $U\dv H$ and $K\dv D$, with $H$ viewed as a functor into $\bbL_2^Y$. We now determine when $KU=\phi^*$ for some context $\phi$ of $\mathcal L$.

\begin{theorem}
\label{ff:thm:criterion-P}
\begin{samepage}
Let $\mathcal L$ be a balanced property-oriented frame over $\sV$ and $\bbA$ a separated complete $\sV$-category. The following conditions are equivalent.
\begin{enumerate}[label=(\arabic*)]
\item $\bbA\cong(\CK_\phi)_\infty$ for some context $(X,Y,\phi)$ of $\mathcal L$.
\item There exist sets $X,Y$, a type map $|-|\colon Y\to I$ and $\sV$-adjunctions
\[
 U\dv H\colon\bbA\to\bbL_2^Y\quad\text{and}\quad K\dv D\colon\bbL_1^X\to\bbA
\]
such that
\begin{equation}
\label{ff:eq:power-surjections-P}
 UH=DK=\id_{\bbA}
\end{equation}
and
\begin{equation}
\label{ff:eq:composite-P}
 \operatorname{ev}_xKU\delta(y,-)\in\{p\conj_{|y|}-\mid p\in P\}
\end{equation}
for all $x\in X$ and $y\in Y$.
\end{enumerate}
\end{samepage}
\end{theorem}
\begin{proof}
$(1)\Rightarrow(2)$. Identify $\bbA$ with $(\CK_\phi)_\infty$ and let $H$ be the inclusion into $\bbL_2^Y$. Put
\[
 Ug=\phi_*\phi^*g,\quad Ka=\phi^*Ha,\quad Df=\phi_*f.
\]
Restricting the Kan adjunction gives $U\dv H$ and $K\dv D$ with $UH=DK=\id_{\bbA}$. Since $KU=\phi^*\phi_*\phi^*=\phi^*$, \eqref{par:eq:P-TR} gives
\[
 \operatorname{ev}_xKU\delta(y,-)=\phi(x,y)\conj_{|y|}-.
\]

$(2)\Rightarrow(1)$. For each $x\in X$ and $y\in Y$, put
\[
 \phi(x,y)=\bv\{p\in P\mid\operatorname{ev}_xKU\delta(y,-)=p\conj_{|y|}-\}.
\]
The set is nonempty by~\eqref{ff:eq:composite-P} and contains its join since $-\conj_{|y|}v$ preserves arbitrary joins for every $v\in L_2$. As a left adjoint, $KU$ preserves arbitrary joins. Hence~\eqref{eq:power-evaluation} and~\eqref{par:eq:P-TR} give
\[
 (KUg)(x)=\bv_{y\in Y}\operatorname{ev}_xKU\delta(y,g(y))=\bv_{y\in Y}\bigl(\phi(x,y)\conj_{|y|}g(y)\bigr)=(\phi^*g)(x)
\]
for all $g\in L_2^Y$ and $x\in X$. Thus $KU=\phi^*$ and hence $HD=\phi_*$ by uniqueness of right adjoints. Since~\eqref{ff:eq:power-surjections-P} gives
\[
 \phi_*\phi^*=HDKU=HU\quad\text{and}\quad UH=\id_{\bbA},
\]
the conclusion follows as in Theorem~\ref{ff:thm:criterion}.
\end{proof}

By~\eqref{ff:eq:power-components}, the $\sV$-adjunctions in Theorem~\ref{ff:thm:criterion-P}\textup{(2)} have the following components for $y\in Y$ and $x\in X$.
\[
 F(y,-)=U\delta(y,-)\dv\operatorname{ev}_yH=R(y,-)\colon\bbA\to\bbL_2,
\]
\[
 L(x,-)=\operatorname{ev}_xK\dv D\epsilon(x,-)=G(x,-)\colon\bbL_1\to\bbA.
\]
If $KU=\phi^*$, then $D\phi^*=DKU=U$. Thus for all $a\in\bbA_\ob$ and $g\in(\CK_\phi)_\infty$,
\[
 Ha=(R(y,a))_{y\in Y},\quad H^{-1}g=\bv_{y\in Y}F(y,g(y))=\bw_{x\in X}G(x,(\phi^*g)(x)).
\]
As in the formal case, \eqref{ff:eq:power-surjections-P} holds precisely when $F$ is sup-dense and $G$ is inf-dense. In coordinates, for all $a\in\bbA_\ob$,
\begin{equation}
\label{ff:eq:density-P}
 a=\bv_{y\in Y}F(y,R(y,a))=\bw_{x\in X}G(x,L(x,a)).
\end{equation}

For each $y\in Y$, put $i=|y|$. Condition~\eqref{ff:eq:composite-P} means that for every $x\in X$ there exists $p\in P$ such that
\[
 L(x,-)F(y,-)=p\conj_i-\quad\text{and}\quad R(y,-)G(x,-)=-\impltwo_i p.
\]
These equalities are equivalent by Proposition~\ref{prop:balance-property} and uniqueness of adjoints. By adjunction, either amounts to
\[
 F(y,v)\le G(x,u)\iff p\conj_i v\le u
\]
for all $u\in L_1$ and $v\in L_2$. The corresponding hom equality is precisely~\eqref{par:eq:P-mixed} with $\phi(x,y)=p$. Thus~\eqref{ff:eq:power-surjections-P} and~\eqref{ff:eq:composite-P} give the component form of the density and compatibility conditions in Theorem~\ref{par:thm:P}.

For a fixed $i\in I$, distinct $p\in P$ may induce the same map $p\conj_i-$. The following proposition expresses the join in the proof of Theorem~\ref{ff:thm:criterion-P} as a meet of residuals.

\begin{proposition}
\label{ff:prop:extremal-context-P}
Let $(X,Y,\phi)$ be a context of a balanced property-oriented frame $\mathcal L$ over $\sV$. For the given type map $|-|\colon Y\to I$, the greatest $P$-valued relation on $X\times Y$ inducing the same restricted Kan adjunction as $\phi$ is given by
\[
 \widehat\phi(x,y)=\bw_{v\in L_2}(\phi(x,y)\conj_i v)\implone^i v=\bw_{\phi(x,y)\le u\implone^i v}u\implone^i v
\]
for all $x\in X$ and $y\in Y$, where $i=|y|$.
\end{proposition}
\begin{proof}
For any $\psi\colon X\times Y\to P$, \eqref{par:eq:P-TR} gives $(\psi^*\delta(y,v))(x)=\psi(x,y)\conj_{|y|}v$. Since $\phi^*$ and $\psi^*$ preserve joins, they coincide if and only if they agree on all $\delta(y,v)$ by~\eqref{eq:power-evaluation}. By uniqueness of right adjoints and residuation, $\psi$ therefore induces the same adjunction as $\phi$ if and only if
\[
 \psi(x,y)\le u\implone^i v\iff\phi(x,y)\le u\implone^i v
\]
for all $x\in X$, $y\in Y$, $u\in L_1$ and $v\in L_2$, where $i=|y|$. The meet of all such upper bounds of $\phi(x,y)$ satisfies this equivalence and lies above every such $\psi(x,y)$. For fixed $v$, the least admissible $u$ is $\phi(x,y)\conj_i v$, giving the first expression.
\end{proof}

The restricted Kan adjunction uniquely determines the relation for every choice of $X,Y$ and $|-|\colon Y\to I$ if and only if $\implone^i\colon L_1\times L_2\to P$ is $\wedge$-dense for every $i\in I$. Indeed, $\wedge$-density gives $\widehat\phi=\phi$. Conversely, applying this equality to singleton contexts of type $i$ with arbitrary value $p\in P$ gives $p=\bw_{p\le u\implone^i v}u\implone^i v$. By Proposition~\ref{ff:prop:extremal-context-P} and the component form of~\eqref{ff:eq:composite-P}, the greatest relation with $KU=\phi^*$ in Theorem~\ref{ff:thm:criterion-P}\textup{(2)} is given by
\begin{equation}
\label{ff:eq:kan-entries}
 \widehat\phi(x,y)=\bw_{v\in L_2}L(x,F(y,v))\implone^{|y|}v=\bw_{F(y,v)\le G(x,u)}u\implone^{|y|}v.
\end{equation}

We now fix the type map $|-|\colon Y\to I$ and consider the case in which $H$ in Theorem~\ref{ff:thm:criterion-P} is the inclusion into $\bbL_2^Y$.

\begin{corollary}
\label{ff:cor:meet-generators-P}
Let $\mathcal L$ be a balanced property-oriented frame over $\sV$ and $|-|\colon Y\to I$ a type map. A full $\sV$-subcategory $\bbB$ of $\bbL_2^Y$ equals $(\CK_\phi)_\infty$ for some context $(X,Y,\phi)$ of $\mathcal L$ with this type map if and only if, for some $C\subseteq P^Y$, $\bbB_\ob$ is generated under arbitrary meets in $L_2^Y$ by
\[
 \{(u\impltwo_{|y|}p(y))_{y\in Y}\mid p\in C,\ u\in L_1\}.
\]
\end{corollary}
\begin{proof}
For any context $(X,Y,\phi)$ with the given type map, the image $(\CK_\phi)_\infty$ of the right adjoint $\phi_*$ is closed under arbitrary meets and cotensors in $\bbL_2^Y$. By~\eqref{eq:power-evaluation} and~\eqref{par:eq:P-TR},
\[
 \phi_*f=\bw_{x\in X}\phi_*\epsilon(x,f(x))\quad\text{and}\quad\phi_*\epsilon(x,u)=(u\impltwo_{|y|}\phi(x,y))_{y\in Y}.
\]
Thus $C=\{\phi(x,-)\mid x\in X\}$ gives the required generators. Conversely, take $X=C$ and $\phi(p,y)=p(y)$. The same decomposition gives $(\CK_\phi)_\infty=\bbB$.
\end{proof}

We derive the results for multi-adjoint object-oriented frames from the property-oriented case by passing to opposite $\sV$-categories. Let $\mathcal L=(\bbL_1,\bbL_2,P,(\conj_i)_{i\in I})$ be a balanced object-oriented frame over $\sV$. Its associated property-oriented and formal frames are given by
\[
 \mathcal L^{\mathrm P}=(\bbL_1^\op,\bbL_2^\op,P,(\conj_i^{\mathrm P})_{i\in I}),\quad p\conj_i^{\mathrm P}v=v\implone^i p,
\]
\[
 \mathcal L^{\mathrm F}=(\bbL_1,\bbL_2^\op,P^\op,(\conj_i^{\mathrm F})_{i\in I}),\quad u\conj_i^{\mathrm F}v=v\impltwo_i u.
\]
Indeed, for all $i\in I$, $u\in L_1$, $v\in L_2$ and $p\in P$,
\[
 p\conj_i^{\mathrm P}v\le_{L_1^\op}u\iff u\conj_i p\le_{L_2}v\iff u\conj_i^{\mathrm F}v\le_{P^\op}p.
\]
In particular, the implications in $\mathcal L^{\mathrm P}$ are
\[
 u\implone_{\mathrm P}^i v=v\impltwo_i u\quad\text{and}\quad u\impltwo_i^{\mathrm P}p=u\conj_i p.
\]
These constructions are reversible by residuation. Propositions~\ref{prop:balance-formal}, \ref{prop:balance-property} and~\ref{prop:balance-object} show that the three balance conditions are equivalent.

For a context $(X,Y,\phi)$ of $\mathcal L$, denote by $\phi^{\mathrm P}$ and $\phi^{\mathrm F}$ the same function with the same type map $|-|\colon Y\to I$, viewed as a $P$-valued and a $P^\op$-valued relation, respectively (cf.~\cite[Lemma~5.2]{ShenTang2022}). By~\eqref{rep:eq:formal-fibre-isbell}, \eqref{par:eq:P-TR} and~\eqref{par:eq:O-TR}, the restricted adjunctions satisfy
\[
 (\phi^{\mathrm P})^*=\phi_\dagger=\big((\phi^{\mathrm F})^\downarrow\big)^\op\quad\text{and}\quad (\phi^{\mathrm P})_*=\phi^\dagger=\big((\phi^{\mathrm F})_\uparrow\big)^\op.
\]
Hence~\eqref{eq:adjoint-fixed-iso} gives
\begin{equation}
\label{eq:associated-fibres}
 (\CK_{\phi^{\mathrm P}})_\infty=(\CK^\dagger_\phi)_{-1}\cong\big((\CM_{\phi^{\mathrm F}})_0\big)^\op.
\end{equation}

\begin{proposition}
\label{prop:coordinates-O}
\begin{samepage}
Let $(X,Y,\phi)$ be a context of a balanced object-oriented frame $\mathcal L$ over $\sV$ and $\bbA$ a separated complete $\sV$-category. For any $\sV$-functors
\[
 F\colon Y\times L_2\to\bbA\quad\text{and}\quad G\colon X\times L_1\to\bbA
\]
satisfying~\eqref{par:eq:O-mixed}, the following conditions are equivalent.
\begin{enumerate}[label=(\arabic*)]
\item $F$ is $\vee$-dense and $G$ is $\wedge$-dense.
\item $F\colon Y\otimes\bbL_2^\op\to\bbA$ is a sup-dense $\sV$-bifunctor and $G\colon X\otimes\bbL_1^\op\to\bbA$ is an inf-dense $\sV$-bifunctor.
\end{enumerate}
In this case, there exists a $\sV$-isomorphism $H\colon\bbA\to(\CK^\dagger_\phi)_{-1}$ such that
\[
 F(y,-)\dv\operatorname{ev}_y H\colon\bbA\to\bbL_2^\op\quad\text{and}\quad \operatorname{ev}_x\phi_\dagger H\dv G(x,-)\colon\bbL_1^\op\to\bbA
\]
for all $y\in Y$ and $x\in X$.
\end{samepage}
\end{proposition}
\begin{proof}
In $\mathcal L^{\mathrm P}$, \eqref{par:eq:P-mixed} becomes~\eqref{par:eq:O-mixed}. Apply Proposition~\ref{prop:coordinates-P} and~\eqref{eq:associated-fibres}.
\end{proof}

\begin{theorem}
\label{ff:thm:criterion-O}
\begin{samepage}
Let $\mathcal L$ be a balanced object-oriented frame over $\sV$ and $\bbA$ a separated complete $\sV$-category. The following conditions are equivalent.
\begin{enumerate}[label=(\arabic*)]
\item $\bbA\cong(\CK^\dagger_\phi)_{-1}$ for some context $(X,Y,\phi)$ of $\mathcal L$.
\item There exist sets $X,Y$, a type map $|-|\colon Y\to I$ and $\sV$-adjunctions
\[
 U\dv H\colon\bbA\to(\bbL_2^\op)^Y\quad\text{and}\quad K\dv D\colon(\bbL_1^\op)^X\to\bbA
\]
such that
\begin{equation}
\label{ff:eq:power-surjections-O}
 UH=DK=\id_{\bbA}
\end{equation}
and
\begin{equation}
\label{ff:eq:composite-O}
 \operatorname{ev}_yHD\epsilon(x,-)\in\{-\conj_{|y|}p\mid p\in P\}
\end{equation}
for all $x\in X$ and $y\in Y$.
\end{enumerate}
\end{samepage}
\end{theorem}
\begin{proof}
Apply Theorem~\ref{ff:thm:criterion-P} to $\mathcal L^{\mathrm P}$. For $i=|y|$, condition~\eqref{ff:eq:composite-P} becomes $\operatorname{ev}_xKU\delta(y,-)=-\implone^i p$ for some $p\in P$. By~\eqref{eq:power-evaluation} and Proposition~\ref{prop:balance-object}, taking right adjoints gives the equivalent equality
\[
 \operatorname{ev}_yHD\epsilon(x,-)=-\conj_i p.\qedhere
\]
\end{proof}

With the component notation introduced after Theorem~\ref{ff:thm:criterion-P}, the density formula~\eqref{ff:eq:density-P} still holds. In the original orders on $L_1$ and $L_2$, we have
\[
 R(y,a)=\bw\{v\mid F(y,v)\le a\}\quad\text{and}\quad L(x,a)=\bv\{u\mid a\le G(x,u)\}.
\]
For each $y\in Y$, put $i=|y|$. Condition~\eqref{ff:eq:composite-O} means that for every $x\in X$ there exists $p\in P$ such that
\[
 R(y,-)G(x,-)=-\conj_i p\quad\text{and}\quad L(x,-)F(y,-)=-\implone^i p,
\]
or equivalently,
\[
 F(y,v)\le G(x,u)\iff u\conj_i p\le v
\]
for all $u\in L_1$ and $v\in L_2$. The corresponding hom equality is~\eqref{par:eq:O-mixed} with $\phi(x,y)=p$.

\begin{proposition}
\label{ff:prop:extremal-context-O}
Let $(X,Y,\phi)$ be a context of a balanced object-oriented frame $\mathcal L$ over $\sV$. For the given type map $|-|\colon Y\to I$, the greatest $P$-valued relation on $X\times Y$ inducing the same restricted dual Kan adjunction as $\phi$ is given by
\[
 \widehat\phi(x,y)=\bw_{u\in L_1}(u\conj_i\phi(x,y))\impltwo_i u=\bw_{\phi(x,y)\le v\impltwo_i u}v\impltwo_i u
\]
for all $x\in X$ and $y\in Y$, where $i=|y|$.
\end{proposition}
\begin{proof}
Apply Proposition~\ref{ff:prop:extremal-context-P} to $\mathcal L^{\mathrm P}$ and use $u\implone_{\mathrm P}^i v=v\impltwo_i u$. For fixed $u$, the least $v$ satisfying $\phi(x,y)\le v\impltwo_i u$ is $u\conj_i\phi(x,y)$.
\end{proof}

Consequently, the restricted dual Kan adjunction uniquely determines the relation for every choice of $X,Y$ and $|-|\colon Y\to I$ if and only if $\impltwo_i\colon L_2\times L_1\to P$ is $\wedge$-dense for every $i\in I$. By Proposition~\ref{ff:prop:extremal-context-O} and the component form of~\eqref{ff:eq:composite-O}, the greatest relation with $HD=\phi^\dagger$ in Theorem~\ref{ff:thm:criterion-O}\textup{(2)} is given by
\begin{equation}
\label{ff:eq:dual-kan-entry}
 \widehat\phi(x,y)=\bw_{u\in L_1}R(y,G(x,u))\impltwo_{|y|}u=\bw_{F(y,v)\le G(x,u)}v\impltwo_{|y|}u.
\end{equation}

\begin{corollary}
\label{ff:cor:meet-generators-O}
Let $\mathcal L$ be a balanced object-oriented frame over $\sV$ and $|-|\colon Y\to I$ a type map. A full $\sV$-subcategory $\bbB$ of $(\bbL_2^\op)^Y$ equals $(\CK^\dagger_\phi)_{-1}$ for some context $(X,Y,\phi)$ of $\mathcal L$ with this type map if and only if, for some $C\subseteq P^Y$, $\bbB_\ob$ is generated under arbitrary meets in $(L_2^\op)^Y$ by
\[
 \{(u\conj_{|y|}p(y))_{y\in Y}\mid p\in C,\ u\in L_1\}.
\]
\end{corollary}
\begin{proof}
Apply Corollary~\ref{ff:cor:meet-generators-P} to $\mathcal L^{\mathrm P}$, noting that $u\impltwo_i^{\mathrm P}p=u\conj_i p$ and that meets in $(L_2^\op)^Y$ are pointwise joins in $L_2$.
\end{proof}

By~\eqref{eq:associated-fibres}, the bounds and the finite test following Example~\ref{ff:ex:nonmaximal-polar} apply also to the property-oriented and object-oriented cases by passing to the associated formal frame and $\bbA^\op$. For finite $A$, one may thus retain at most one row per meet-irreducible element other than $\top_A$ and one column per join-irreducible element other than $\bot_A$.

\begin{example}
\label{ff:ex:closure-systems}
Let $\bbL_1=\bbL_2=\sV$, $P=V$ and $\conj=*$ in each of the following cases.
\begin{enumerate}[label=(\arabic*)]
\item \emph{Formal case.} The generators in Corollary~\ref{ff:cor:meet-generators} are the cotensors $\ct{v}{p}=(v\ra p(x))_{x\in X}$. Thus a full $\sV$-subcategory of $\sV^X$ equals $(\CM_\phi)_0$ for some context if and only if it is closed under arbitrary meets and cotensors (cf.~\cite{Belohlavek2004} and~\cite[Theorem~3(a)]{BelohlavekKonecny2016}).
\item \emph{Property-oriented case.} The generators in Corollary~\ref{ff:cor:meet-generators-P} are $(p(y)\ra u)_{y\in Y}$. For the G\"odel quantale $\sV=(\{0<a<1\},\wedge,1)$ and a singleton $Y$, the set $\{a,1\}$ is closed under arbitrary meets and cotensors. Yet generating $a$ requires the row $p=1$, which also yields $0$.
\item \emph{Object-oriented case.} The generators in Corollary~\ref{ff:cor:meet-generators-O} are the tensors $u\otimes p=(u*p(y))_{y\in Y}$ in $\sV^Y$. Thus a full $\sV$-subcategory $\bbB$ of $(\sV^\op)^Y$ equals $(\CK^\dagger_\phi)_{-1}$ for some context if and only if $\bbB_\ob$ is closed under arbitrary joins and tensors in $\sV^Y$.
\end{enumerate}
For $\sV=\two$, the respective families of generators are $\{\top,p\}$, $\{\top,\neg p\}$ and $\{\bot,p\}$. The first two cases yield all ordinary closure systems on $X$ and $Y$, respectively~\cite{GanterWille1999}. The third yields all families of subsets of $Y$ closed under arbitrary unions, ordered by reverse inclusion.
\end{example}

The following example shows that, for a fixed formal frame, the underlying complete lattice of a separated complete $\sV$-category need not determine its representability.

\begin{example}
\label{ff:ex:enrichment}
Let $\sV=(\{0<a<1\},\wedge,1)$ be the three-element G\"odel quantale. Take $\bbL_1=\bbL_2=\sV$, $P=\two=\{0,1\}$ and define $u\conj v=1$ if $u=v=1$ and $u\conj v=0$ otherwise. This gives a balanced formal frame. A separated complete $\sV$-category $\bbA$ is representable by this frame if and only if
\[
 \bbA(b,c)\ge a\quad\text{for all }b,c\in\bbA_\ob.
\]
Indeed, $p\implone 0=p\implone a=1$ and $p\implone 1=a\vee p$ for all $p\in\two$. By~\eqref{ff:eq:block-image}, the maps $a\vee\phi(-,y)$ for $y\in Y$ generate the objects of $(\CM_\phi)_0$ under arbitrary meets. Thus all fixed points take values in $\{a,1\}$, giving the required bound by~\eqref{rep:eq:fibre-homs}. Conversely, if all homs in $\bbA$ are at least $a$, take $X=Y=\bbA_\ob$ and let $\phi$ be the characteristic function of the underlying order. Then $a\vee\phi(-,y)=\bbA(-,y)$ for each $y\in Y$. These representable presheaves are closed under arbitrary meets by~\eqref{eq:fibre-joins-meets}, so the Yoneda embedding gives $\bbA\cong(\CM_\phi)_0$ by Lemma~\ref{lem:yoneda} and separatedness.

In particular, the full $\sV$-subcategories $\{a,1\}$ and $\{0,1\}$ of $\sV$ are both complete by Example~\ref{ff:ex:closure-systems}\textup{(1)}, since they are closed under arbitrary meets and cotensors. Their underlying lattices are isomorphic. Only $\{a,1\}$ is representable by the present frame, since $\sV(1,a)=a$ and $\sV(1,0)=0$.
\end{example}

We now consider the case $\sV=\two$, in which every multi-adjoint frame is balanced and separated complete $\sV$-categories are precisely complete lattices. We say that a frame $\mathcal L$ \emph{represents} a complete lattice $A$ if $A$ is isomorphic to the concept lattice of some context of $\mathcal L$.

\begin{theorem}
\label{ff:thm:boolean-formal}
For a formal frame $\mathcal L$, the following conditions are equivalent.
\begin{enumerate}[label=(\arabic*)]
\item $\mathcal L$ represents every complete lattice.
\item $\mathcal L$ represents $\two$.
\item There exist $i\in I$ and $p\in P$ such that $p\implone^i-$ takes exactly two values.
\item There exist $i\in I$, $p\in P$, $u_0<\top_{L_1}$ and $v_0<\top_{L_2}$ such that
\begin{equation}
\label{ff:eq:boolean-threshold}
 u\conj_i v\le p\iff u\le u_0\ \text{or}\ v\le v_0
\end{equation}
for all $u\in L_1$ and $v\in L_2$.
\end{enumerate}
\end{theorem}
\begin{proof}
$(1)\Rightarrow(2)$ is clear.

$(2)\Rightarrow(3)$. Suppose that a context $(X,Y,\phi)$ represents $\two$. By~\eqref{ff:eq:formal-composite}, each map $\phi(x,y)\implone^{|y|}-$ factors through $\two$ and hence takes at most two values. If all these maps were constant, each would take only the value $\top_{L_1}$, since $\phi(x,y)\implone^{|y|}\bot_{L_2}=\top_{L_1}$. Then $\phi^\downarrow$ would be constant by~\eqref{rep:eq:formal-fibre-isbell}, contradicting $\im\phi^\downarrow=(\CM_\phi)_0\cong\two$.

\begin{samepage}
$(3)\Leftrightarrow(4)$. For fixed $i\in I$ and $p\in P$, we have
\[
 p\implone^i\bot_{L_2}=\top_{L_1}\quad\text{and}\quad p\implone^i v=\top_{L_1}\iff v\le p\impltwo_i\top_{L_1}.
\]
Thus $p\implone^i-$ takes exactly two values if and only if
\[
 p\implone^i v=
 \begin{cases}
 \top_{L_1}&\text{if }v\le v_0,\\
 u_0&\text{otherwise},
 \end{cases}
\]
where $u_0=p\implone^i\top_{L_2}<\top_{L_1}$ and $v_0=p\impltwo_i\top_{L_1}<\top_{L_2}$. By residuation, this is equivalent to~\eqref{ff:eq:boolean-threshold}.
\end{samepage}

$(4)\Rightarrow(1)$. Let $A$ be a complete lattice. Take $X=Y=A$, put $|y|=i$ for all $y\in Y$ and define
\[
 \phi(x,y)=\begin{cases}\top_P&\text{if }x\le y,\\ p&\text{otherwise}\end{cases}
 \quad\text{and}\quad
 f_y(x)=\begin{cases}\top_{L_1}&\text{if }x\le y,\\ u_0&\text{otherwise}.\end{cases}
\]
By~\eqref{ff:eq:boolean-threshold}, $\phi(-,y)\implone^i v$ is the constant map with value $\top_{L_1}$ if $v\le v_0$ and equals $f_y$ otherwise. Hence, by~\eqref{ff:eq:block-image}, the objects of $(\CM_\phi)_0$ are generated under arbitrary meets by the maps $f_y$ for $y\in A$. Since
\[
 f_y\le f_z\iff y\le z\quad\text{and}\quad \bw_{y\in B}f_y=f_{\bw B}
\]
for all $y,z\in A$ and $B\subseteq A$, the assignment $y\mapsto f_y$ gives an isomorphism $A\cong(\CM_\phi)_0$.
\end{proof}

By symmetry, condition~\textup{(3)} in Theorem~\ref{ff:thm:boolean-formal} may equivalently be stated with $p\impltwo_i-$ in place of $p\implone^i-$. For instance, the underlying formal frame of Example~\ref{ff:ex:enrichment} satisfies~\eqref{ff:eq:boolean-threshold} with $p=0$ and $u_0=v_0=a$. Thus it represents every complete lattice over $\two$.

By~\eqref{eq:associated-fibres}, a property-oriented or object-oriented frame represents a complete lattice $A$ if and only if its associated formal frame represents $A^\op$. Since $\two^\op\cong\two$ and taking opposites preserves the class of complete lattices, Theorem~\ref{ff:thm:boolean-formal} yields the following two corollaries.

\begin{corollary}
\label{ff:cor:boolean-P}
A property-oriented frame $\mathcal L$ represents every complete lattice if and only if it represents $\two$.
\end{corollary}

\begin{corollary}
\label{ff:cor:boolean-O}
An object-oriented frame $\mathcal L$ represents every complete lattice if and only if it represents $\two$.
\end{corollary}

In all three cases, it suffices to consider contexts with one attribute and one object when testing the representability of $\two$. If such a context represents $\two$, its type $i$ and relation value $p$ can be used to represent every complete lattice. By the construction in Theorem~\ref{ff:thm:boolean-formal} and~\eqref{eq:associated-fibres}, the relation takes values in $\{p,\top_P\}$ in the formal case and in $\{p,\bot_P\}$ in the other two cases.

\section{Concluding remarks}
\label{sec:scope}
\begin{samepage}

The diagram below shows how our main results are related. By restricting the Isbell, Kan and dual Kan adjunctions to suitable fibres, we obtain representation theorems for multi-adjoint formal, property-oriented and object-oriented concept lattices, respectively. In each case, the sup-dense and inf-dense functors give rise to a pair of $\sV$-adjunctions. By characterizing the pairs that arise from contexts of a fixed balanced multi-adjoint frame over $\sV$, we determine which separated complete $\sV$-categories the frame represents. In particular, a multi-adjoint frame over $\two$ represents every complete lattice if and only if it represents the two-element chain.

\begin{center}
\begin{tikzpicture}[result/.style={draw,align=center,font=\small,inner xsep=5pt,inner ysep=4pt,minimum height=33pt},branch/.style={result,text width=128pt},link/.style={->,thin}]
\node[branch] (isbell) at (-153pt,0) {Isbell adjunction\\$(\CM_\phi)_q$ (Theorem~\ref{thm:fibre-isbell})};
\node[branch] (kan) at (0,0) {Kan adjunction\\$(\CK_\phi)_q$ (Theorem~\ref{thm:fibre-kan})};
\node[branch] (dual) at (153pt,0) {Dual Kan adjunction\\$(\CK^\dagger_\phi)_q$ (Theorem~\ref{thm:fibre-dual-kan})};
\node[branch] (formal) at (-153pt,-57pt) {Formal frame\\$(\CM_\phi)_0$ (Theorem~\ref{rep:thm:representation})};
\node[branch] (property) at (0,-57pt) {Property-oriented frame\\$(\CK_\phi)_\infty$ (Theorem~\ref{par:thm:P})};
\node[branch] (object) at (153pt,-57pt) {Object-oriented frame\\$(\CK^\dagger_\phi)_{-1}$ (Theorem~\ref{par:thm:O})};
\node[result,minimum width=275pt] (fixed) at (0,-118pt) {Representability over a fixed multi-adjoint frame\\(Theorems~\ref{ff:thm:criterion}, \ref{ff:thm:criterion-P} and~\ref{ff:thm:criterion-O})};
\node[result,minimum width=275pt] (lattices) at (0,-181pt) {$\mathcal L$ represents every complete lattice $\iff$ $\mathcal L$ represents $\two$\\(Theorem~\ref{ff:thm:boolean-formal} and Corollaries~\ref{ff:cor:boolean-P} and~\ref{ff:cor:boolean-O})};
\draw[link] (isbell) -- (formal);
\draw[link] (kan) -- (property);
\draw[link] (dual) -- (object);
\draw[link] (formal.south) -- ([xshift=-100pt]fixed.north);
\draw[link] (property) -- (fixed);
\draw[link] (object.south) -- ([xshift=100pt]fixed.north);
\draw[link] (fixed) -- node[right,font=\small] {$\sV=\two$} (lattices);
\end{tikzpicture}
\end{center}
\end{samepage}

\section*{Acknowledgement}

The author acknowledges the support of the National Natural Science Foundation of China (No.~12371460).

\section*{Declaration of generative AI and AI-assisted technologies in the manuscript preparation process}
During the preparation of this work, the author used ChatGPT to assist with language refinement and manuscript organization. The author reviewed and revised the resulting content and takes full responsibility for the published article.

\bibliographystyle{abbrv}
\bibliography{references}

\end{document}